\documentclass{article}

\usepackage{amssymb}
\usepackage{graphicx} 
\usepackage{ulem}
\usepackage{cite} 
\usepackage{bm}
\usepackage{algorithm}
\usepackage{algpseudocode}
\usepackage{algorithmicx}
\usepackage[mathscr]{euscript}
\usepackage{subcaption}
\usepackage{contour}
\usepackage{amsmath}
\usepackage{mathtools,geometry}
\usepackage{mathabx}
\usepackage{tikz}
\usepackage{pgfplots}
\usepackage{pgfplotstable}
\usepgfplotslibrary{groupplots}
\pgfplotsset{compat=1.18}
\usetikzlibrary{calc}
\makeatletter
\pgfdeclareplothandler{\pgfplothandlerdots}{}{point macro=\pgf@plot@dots@point}
\def\pgf@plot@dots@point#1{%
  \pgf@process{#1}%
  \pgf@xa=\pgf@x \pgf@ya=\pgf@y
  \pgfpathmoveto{\pgfqpoint{\pgf@xa}{\pgf@ya}}%
  \advance\pgf@xa by 0.01pt
  \pgfpathlineto{\pgfqpoint{\pgf@xa}{\pgf@ya}}}
\tikzset{dot plot/.code={\let\tikz@plot@handler=\pgfplothandlerdots}}
\makeatother
\usepackage{amsthm}
\usepackage{placeins}
\usepackage{comment}
\usepackage{booktabs} 
\usepackage[
    colorlinks=true,
    linkcolor=green!50!black,
    citecolor=green!50!black,
    urlcolor=blue,
    linktoc=page
]{hyperref}

\newcommand{\spysize}{0.27\textwidth}   
\newcommand{\spyn}{2000}                
\pgfplotsset{
  spy plot/.style={
    scale only axis, width=\spysize, height=\spysize,
    xmin=0, xmax=\spyn+1, ymin=0, ymax=\spyn+1, y dir=reverse,
    xtick={0,500,...,\spyn}, ytick={0,500,...,\spyn},
    tick label style={font=\scriptsize}, label style={font=\scriptsize},
    /pgf/number format/set thousands separator={},
    title style={font=\small, at={(0.5,1)}, anchor=south, yshift=2pt},
  },
}
\newcommand{\spyruns}[2]{%
  \pgfmathsetlengthmacro{\spyunit}{\spysize/(\spyn+1)}%
  \begin{scope}[shift={(#1.north west)}, x=\spyunit, y=-\spyunit]
    \clip (0,0) rectangle (\spyn+1,\spyn+1);
    \draw[blue!75!black, line width=1pt, line cap=round] plot file {#2};
  \end{scope}}

\newcommand{\mat}[1]{\ensuremath{{\mathbf{\MakeUppercase{#1}}}}}

\makeatletter

\renewcommand{\vec}[1]{%
  \ifcat\relax\noexpand#1%
    \ensuremath{\boldsymbol{\lowercase{#1}}}%
  \else
    \ensuremath{\mathbf{\lowercase{#1}}}%
  \fi
}

\newcommand{\R}{\mathbb{R}}
\newcommand{\N}{\mathbb{N}}

\newtheorem{theorem}{Theorem}
\newtheorem{definition}[theorem]{Definition}
\newtheorem{lemma}[theorem]{Lemma}
\newtheorem{corollary}[theorem]{Corollary}

\title{Reliable Randomized Estimators for Leverage Scores, Matrix Coherence, and Lewis Weights}
\author{Davide Palitta\thanks{Dipartimento di Matematica and (AM)$^2$,
Alma Mater Studiorum Universit\`a di Bologna,
Piazza di Porta San Donato  5, I-40127 Bologna, Italy,
{\tt \{davide.palitta,sascha.portaro\}@unibo.it}.}\and Sascha Portaro\footnotemark[1]}
\date{\today}

\begin{document}

\maketitle

\begin{abstract}
We study the approximation of statistical leverage scores, matrix coherence, and Lewis weights using randomized approximations of dominant singular subspaces. While the former quantities play a central role in randomized sampling algorithms, their computation typically requires access to accurate singular subspace information and may therefore constitute a significant computational bottleneck for large-scale problems. We show that the randomized range finder algorithm provides an effective alternative for estimating these quantities without explicitly computing a deterministic truncated singular value decomposition.

Our analysis first establishes deterministic perturbation bounds for statistical leverage scores and matrix coherence in terms of the largest principal angle between the exact and approximate dominant left singular subspaces. These estimates are then combined with convergence results for randomized subspace iteration to obtain explicit bounds on the approximation error in terms of the singular value gap and the number of power iterations. We subsequently investigate the more involved case of Lewis weights, whose nonlinear implicit definition introduces additional difficulties. We prove a perturbation result in which the logarithmic distance between the exact and approximate Lewis weights is controlled by the underlying subspace approximation error, together with a conditioning factor associated with the corresponding scaling matrix.

Numerical experiments support our theoretical results and show that randomized subspace approximations can provide highly accurate estimates of leverage scores, matrix coherence, and Lewis weights at substantially reduced computational cost.

\end{abstract}

\section{Introduction}

Randomized algorithms have become one of the main computational paradigms in modern numerical linear algebra for a variety of large-scale problems; see, e.g., the recent surveys~\cite{KT_survey,EKN_survey}. During the last decade, randomized sketching techniques have led to algorithms that are both computationally efficient and accompanied by rigorous probabilistic error guarantees. Among these methods, the randomized range finder algorithm (RRF) and the randomized singular value decomposition (RSVD) have become standard tools for constructing matrix low-rank approximations whose accuracy approaches that of the truncated singular value decomposition while requiring significantly lower computational costs. We refer the reader to the surveys and monographs by Halko et al.~\cite{Halko2010}, Martinsson and Tropp~\cite{Martinsson_Tropp_2020}, and Mahoney~\cite{Mahoney2011}.

Randomized techniques have become fundamental building blocks also in matrix approximation algorithms based on row and column sampling. The effectiveness of these methods strongly depends on suitable importance measures associated with the rows and columns of the input matrix. Two of the most prominent examples are the statistical leverage scores and the matrix coherence, which quantify the localization of the dominant singular subspaces and determine the sampling complexity of several randomized algorithms, including CUR decompositions, randomized least-squares solvers, matrix completion, and Nystr\"om methods~\cite{Drineas2008, Drineas2012, Dasgupta2009, Mahoney2011}. Lewis weights, originally introduced by Lewis~\cite{Lewis1978}, have more recently emerged as appropriate sampling probabilities for $\ell_h$ regression problems and have found numerous applications in randomized numerical linear algebra~\cite{Cohen2015, Clarkson2017}.

The computation of all these measures -- leverage scores, matrix coherence, and Lewis weights -- remains however computationally demanding. Several approaches have been proposed to estimate leverage scores using rank-revealing methods and randomized dimensionality reduction techniques, avoiding the direct computation of a truncated SVD~\cite{Sobczyk2021}. Exact leverage scores and coherence require access to the dominant singular subspace of the matrix, typically obtained through a truncated singular value decomposition, while Lewis weights are defined implicitly through a nonlinear fixed-point problem involving leverage scores of a suitably reweighted matrix. For large-scale problems, these computations may dominate the overall computational cost, reducing the practical advantage of randomized sampling methods.

The purpose of this work is to show that the dominant singular subspace produced by RRF can also be used to accurately estimate leverage scores, matrix coherence, and Lewis weights. Rather than analyzing the approximation error of the low-rank reconstruction itself, we study the approximation of the geometric quantities that govern randomized sampling algorithms; this novel viewpoint in the randomization-based setting we are interested in is the main contribution of this work.
Our analysis exploits recent bounds on the canonical angles between exact and randomized singular subspaces~\cite{Saibaba2019, Dong2024, Townsend2026}. Similar tools, though in a deterministic setting, have been adopted in~\cite{HIW2015} to study the distance between the leverage scores of a matrix $\mat{A}$ and a perturbed $\mat{A}+\Delta \mat{A}$ where the quality of the developed bounds depends on the properties of the 
(deterministic) perturbation $\Delta \mat{A}$.

In the following, we first derive deterministic perturbation estimates for statistical leverage scores and matrix coherence, showing that their approximation errors are directly controlled by the largest principal angle between the exact and approximate dominant left singular subspaces. By combining these estimates with existing convergence results for randomized subspace iteration~\cite{Saibaba2019,Halko2010}, we obtain explicit bounds that quantify the dependence of the approximation error on the singular value gap of $\mat{A}$ and the algorithmic parameters adopted in RRF like the nature of the sketching matrix $\mat{\Omega}$, the oversampling parameter $p$,  and the number of power iterations $q$.
The second part of the paper is devoted to Lewis weights. Owing to their implicit nonlinear definition, their analysis is considerably more involved. We establish a perturbation result showing that, under suitable assumptions, the logarithmic distance between the exact and approximate Lewis weights is controlled by the same subspace approximation error met when dealing with (standard) leverage scores, up to a conditioning factor depending on the scaling matrix defining the Lewis weights.

The proposed results provide a theoretical justification for replacing expensive deterministic singular value decompositions by RRF when estimating sampling distributions based on coherence or Lewis weights. We also report a number of numerical results confirming our theoretical analysis and illustrating how highly accurate estimates can be obtained at a substantially reduced computational cost.

\section{Randomized Range Finder (RRF)}
In this section, we recall the main features of the randomized range finder algorithm; see, e.g.,~\cite{Halko2010} for further details. 
Given a matrix $\mat{A}\in\mathbb{R}^{m\times n}$, $m\geq n$, the main goal of RRF is to compute a matrix $\widehat{\mat{U}}\in\mathbb{R}^{m\times \ell}$ with orthonormal columns and such that $\text{Range}(\widehat{\mat{U}})\approx\text{Range}(\mat{A})$. The number of columns $\ell$ of $\widehat{\mat{U}}$ will be crucial in the analysis that follows. 

The structure of RRF is rather simple. Given a target rank $r$, an oversampling parameter $p$, and a number of power iterations $q\geq0$, RRF first constructs $\mat{Y}=(\mat{AA}^\top)^q\mat{A\Omega}$ where $\mat{\Omega}\in\mathbb{R}^{n\times(r+p)}$ is a sketching matrix, often drawn from one's favorite distribution. Then, the skinny QR decomposition of $\mat{Y}$ is performed, namely $\mat{QR}=\mat{Y}$ where $\mat{Q}\in\mathbb{R}^{m\times (r+p)}$ has orthonormal columns. RRF is often stopped here and $\mat{Q}$ is the sought after matrix such that $\text{Range}(\mat{Q})\approx\text{Range}(\mat{A})$. An additional compression step may be performed if one is interested in obtaining an $r$-dimensional approximate subspace in place of a subspace of dimension $r+p$. This is achieved by computing the rank-$r$ truncated SVD of $\mat{Q}^\top\mat{A}$. In particular, if $\mat{W\Sigma V}^\top=\mat{Q}^\top\mat{A}$ denotes the SVD of $\mat{Q}^\top\mat{A}$, RRF returns $\widehat{\mat{U}}=\mat{Q}\widehat{\mat{W}}$ where $\widehat{\mat{W}}$ collects the first $r$ columns of $\mat{W}$. 
The RRF procedure is summarized in Algorithm~\ref{range_finder_SI}.

A couple of considerations are as follows. First, if $q>0$, the matrix $\mat{Y}$ is not computed as outlined in line~\ref{alg:lineY} of Algorithm~\ref{range_finder_SI} but a skinny QR is rather performed after each application of $\mat{A}$ and $\mat{A}^\top$. While this strategy does not change the final subspace produced by RRF in exact arithmetic, it helps in obtaining a more stable numerical procedure in finite precision arithmetic; see~\cite[Remark 4.3]{Halko2010}. Second,
as already mentioned, the compression step in line~\ref{alg:compression} is optional if the goal of RRF is to compute low-rank approximations to $\mat{A}$. For our purposes, however, such step will turn out to be key in obtaining accurate approximations to the leverage scores, coherence, and Lewis weights as shown in the following sections.

The quality of the subspace constructed by RRF depends on a number of things: the singular value distribution of $\mat{A}$ and all the user-provided parameters of Algorithm~\ref{range_finder_SI} as illustrated in the next result. 

\begin{algorithm}[t]
    \caption{RRF~\cite{Halko2010}}\label{range_finder_SI}
    \begin{algorithmic}[1]
        \Require $\mat{A}\in\R^{m\times n}$, target rank $r>0$, oversampling parameter $p>0$, n. of power iterations $q\geq0$.
        \Ensure  $\widehat{\mat{U}} \in \R^{m\times r}$, $\widehat{\mat{U}}^\top\widehat{\mat{U}}=\mat{I}_r$, s.t. $\text{Range}(\widehat{\mat{U}}) \approx \text{Range}(\mat{A})$.
        \State Generate a random sketch matrix $\mathbf{\Omega} \in \R^{n \times (r+p)}$
        \State Compute $\mat{Y} = (\mat{A} \mat{A}^\top)^q \mat{A} \mathbf{\Omega}$\label{alg:lineY}
        \State Compute skinny QR $\mathbf{QR} = \mat{Y}$\label{alg:QR}
        \State Compute SVD $\mat{W} \mat{\Sigma} \mat{V}^\top=\mathbf{Q}^\top\mat{A}$ and define $\widehat{\mat{W}}=\mat{W}[e_1,\ldots,e_r]$\label{alg:compression}
                \State Set $\widehat{\mat{U}}=\mathbf{Q}\widehat{\mat{W}}$ \label{alg:lastline}
    \end{algorithmic}
\end{algorithm}

\begin{theorem}{\rm{{~\cite[Theorem 9]{ZhangetAL2018}}}\label{ThmRRF}
    Given $\mat{A}\in\mathbb{R}^{m\times n}$, $m\geq n$, let $\mat{A}=\mat{U\Sigma V}^\top$ be its SVD and $\sigma_1,\ldots,\sigma_n$ its singular values. For $r,p> 0$ such that $r+p\leq n$ define $\mat{\Sigma}_1=\text{diag}(\sigma_1,\ldots,\sigma_r)\in\mathbb{R}^{r\times r}$ and $\mat{\Sigma}_2=\text{diag}(\sigma_{r+1},\ldots,\sigma_n)\in\mathbb{R}^{(n-r)\times (n-r)}$. Moreover, given $\mat{\Omega}\in\mathbb{R}^{n\times (r+p)}$, partition $\mat{V}^\top \mathbf{\Omega}$ as follows
\begin{equation}
    \begin{array}{cccc}
    & \quad \displaystyle r+p \\
    \mat{V}^\top \mathbf{\Omega} = {\begin{bmatrix} \mathbf{V}_{1}^\top \mathbf{\Omega} \\ \mathbf{V}_{2}^\top \mathbf{\Omega} \end{bmatrix}} & =  {\begin{bmatrix} \mathbf{\Omega}_1 \\ \mathbf{\Omega}_2 \end{bmatrix}} & {\begin{matrix} r  \\ n-r \end{matrix}}
\end{array}
\end{equation}
Then, assuming $\mat{\Omega}_1$ to be full rank and $\gamma_r=\sigma_{r+1}/\sigma_r<1$, it holds
\begin{equation}
   \|\mat{A}-{\mat{Q}}{\mat{Q}}^\top\mat{A}\|_F^2\leq  \|\mat{A}-\widehat{\mat{U}}\widehat{\mat{U}}^\top\mat{A}\|_F^2\leq\|\mat{\Sigma}_2\|_F^2+\gamma_r^{4q}\|\mat{\Sigma}_2\mat{\Omega}_2\mat{\Omega}_1^\dagger\|_F^2, 
\end{equation}
where ${\mat{Q}}\in\mathbb{R}^{m\times (r+p)}$ and $\widehat{\mat{U}}\in\mathbb{R}^{m\times r}$ are the matrices computed by Algorithm~\ref{range_finder_SI} in line \ref{alg:QR} and~\ref{alg:lastline}, respectively, with sketching matrix $\mat{\Omega}$ and parameters $r,p,q$.
}
\end{theorem}

Theorem~\ref{ThmRRF} explains the popularity of RRF. Indeed, this numerical scheme is able to achieve a subspace error close to the best attainable one $\|\mat{\Sigma}_2\|_F$. Moreover, the additional error term $\gamma_r^{4q}\|\mat{\Sigma}_2\mat{\Omega}_2\mat{\Omega}_1^\dagger\|_F^2$ decreases with increasing the number of power iterations $q$. Further characterizations of this latter term can be derived depending on the nature of $\mat{\Omega}$.

Even though Theorem~\ref{ThmRRF} showcases the ability of RRF in providing meaningful approximation subspaces in terms of subspace error, this is not enough to state that RRF can be adopted to compute reliable approximations to the leverage scores, coherence, or Lewis weights of $\mat{A}$ as well. Therefore, in the upcoming analysis we are not making use of the result above but we will rather employ state-of-the-art bounds on the amplitude of the angles between the dominant subspaces of $\text{Range}(\mat{A})$ and the subspace generated by RRF. We will also show a somehow counterintuitive phenomenon. In particular, even though, in general, the matrix $\mat{Q}$ attains a smaller subspace error compared to that achieved by $\widehat{\mat{U}}$, the latter is able to provide better approximations to the leverage scores, coherence, and Lewis weights of the target matrix $\mat{A}$. We will explain what leads to this interesting fact and illustrate the superiority of $\widehat{\mat{U}}$ in practice.

\section{Leverage Scores and Coherence Estimation via RRF}\label{Leverage Scores and Coherence Estimation via RRF}

The aim of this section is to develop efficient randomized estimators for leverage scores and matrix coherence. We thus begin by recalling these notions whose goal is to measure the concentration of the dominant left singular subspace of a matrix on the canonical basis and are widely used to define importance sampling distributions in randomized matrix algorithms.

\begin{definition}[Statistical leverage score and coherence]
Let $\mat{A} \in \R^{m \times n}$ and $\mat{A} = \mat{U} \mat{\Sigma} \mat{V}^\top$ be its SVD decomposition. Then, the statistical leverage scores of $\mat{A}$ are given by
\begin{equation}\label{def_leveragescores}
    \ell_i = \|\mat{UU}^\top e_i\|_2^2=\| e_i^\top\mat{U} \|_2^2, \quad \text{for } i = 1, \dots, m,
\end{equation}
whereas its coherence $\mu$ is given by
\begin{equation}
    \mu = \max_{i=1, \dots, m}{\ell_i}.
\end{equation}
\end{definition}

In many application settings, one is interested in computing the leverage scores and the coherence related to the dominant subspaces of $\mat{A}$ in place of those 
of the whole $\text{Range}(\mat{A})$. This means that, if $\mat{U}_r\in\mathbb{R}^{m\times r}$ collects on its columns the $r$ dominant left singular vectors of $\mat{A}$, then we can consider
\begin{equation}\label{lev_scores_Uk}
\ell^{(r)}_i := \| e_i^\top\mat{U}_{r} \|_2^2, \quad i = 1,\dots,m,\quad \text{and}\quad \mu_r := \max_{i=1,\dots,m} \ell^{(r)}_i.
\end{equation}
In this paper, we are interested in studying how these quantities  $
\ell^{(r)}_i$'s and $\mu_r$ can be well approximated when we replace $\mat{U}_{r}$ with the output of RRF. To this end, let $\widehat{\mat{U}}\in\mathbb{R}^{m\times r}$ be the matrix computed by Algorithm~\ref{range_finder_SI} with target rank $r$, given $p$, $q$, $\mat{\Omega}$. If 
\begin{align}
\widehat{\ell}^{(r)}_i := \| e_i^\top\widehat{\mat{U}} \|_2^2, \quad i = 1,\dots,m,&\quad \widehat{\mu}_r := \max_{i=1,\dots,m} \widehat{\ell}^{(r)}_i,\label{lev_scores_Uk_approx}
\end{align}
we would like to bound the distance between these quantities and the original ones in~\eqref{lev_scores_Uk}.

The main tool for achieving our goal is given by canonical (or principal) angles which indeed provide a quantitative measure of the distance between two subspaces and constitute one of the fundamental instruments in matrix perturbation theory. Canonical angles naturally arise in the analysis of randomized low-rank approximation algorithms, where the quality of the computed singular subspaces is characterized by their deviation from the exact dominant singular subspaces. We refer the reader to the monograph by Stewart and Sun~\cite{StewartSun1990} for a comprehensive treatment of canonical angles and their properties, and to~\cite{Saibaba2019} for their application to the error analysis of randomized range finding. Here we recall only the main properties of canonical angles and those results useful to our analysis.

Let $\mathcal{M},\mathcal{N}\subseteq\mathbb{C}^n$ be two subspaces with
\[
\dim(\mathcal{M}) = \ell, \qquad \dim(\mathcal{N}) = k, \qquad \ell \geq k.
\]
The canonical (or principal) angles between $\mathcal{M}$ and $\mathcal{N}$ provide a quantitative measure of the distance between these two subspaces.
In particular, the principal angles
\[
0 \leq \theta_1 \leq \cdots \leq \theta_k \leq \frac{\pi}{2},
\]
are defined recursively by
\[
\cos(\theta_i) = \max_{\substack{w\in\mathcal{M},\,v\in\mathcal{N}\\
\|w\|_2=\|v\|_2=1}}
|v^*w|,
\]
subject to
\[
w^*w_j = 0, \qquad v^*v_j=0, \qquad j = 1, \ldots, i-1,
\]
where $w_j$ and $v_j$ are such that $\cos(\theta_j)=|v_j^*w_j|$; see, e.g.,~\cite{BjoG73}.
Thus, at each step, $\theta_i$ measures the smallest angle between unit vectors in the two subspaces that are orthogonal to the previously selected principal vectors.
Equivalently, let $\mat{W} \in \mathbb{C}^{n\times\ell}$, $\mat{V} \in \mathbb{C}^{n\times k}$ have orthonormal columns spanning $\mathcal{M}$ and $\mathcal{N}$, respectively. Then the canonical angles are determined by the singular values of $\mat{W}^*\mat{V}$, i.e.,
\[
\sigma_i(\mat{W}^*\mat{V}) = \cos(\theta_i), \qquad i = 1, \ldots, k.
\]
The largest canonical angle $\theta_{\max} = \theta_k$ is commonly used as a measure of the distance between the two subspaces. Indeed, if $\mathcal{P}_{\mathcal{M}}$ and $\mathcal{P}_{\mathcal{N}}$ denote the orthogonal projectors onto the two subspaces $\mathcal{M}$ and $\mathcal{N}$, respectively, then 
$\sin(\theta_i)$, $i=1,\ldots,k$, amount to $k$ singular values of $\mathcal{P}_{\mathcal{M}} - \mathcal{P}_{\mathcal{N}}$; see, e.g.,~\cite{StewartSun1990}. In particular, if $\ell=k$, i.e., $\mathcal{M}$ and $\mathcal{N}$ have the same dimension, it holds
\[
\max_i \sin(\theta_i)= \sin(\theta_{\max}) = \|\mathcal{P}_{\mathcal{M}} - \mathcal{P}_{\mathcal{N}}\|_2;
\]
see, e.g.~\cite{Golub_Van_Loan_book}.

When $\ell > k$, the situation is different. Indeed, if $\mathcal{N}^\perp\subset\mathbb{R}^n$ denotes the subspace orthogonal to $\mathcal{N}$ so that $\mathcal{N}\oplus\mathcal{N}^\perp=\mathbb{R}^n$, 
since $\dim(\mathcal{M}\cap\mathcal{N}^\perp) \geq \ell + (n-k) - n = \ell - k \geq 1$, the subspace $\mathcal{M}$ always contains at least $\ell-k$ directions that are orthogonal to $\mathcal{N}$. These directions are eigenvectors of $\mathcal{P}_{\mathcal{M}} - \mathcal{P}_{\mathcal{N}}$ associated with the eigenvalue $1$, so that $\|\mathcal{P}_{\mathcal{M}} - \mathcal{P}_{\mathcal{N}}\|_2 = 1$ independently of the canonical angles. The largest canonical angle only measures how well $\mathcal{N}$ is contained in $\mathcal{M}$, namely
\[
\sin(\theta_{\max}) = \|(\mat{I} - \mathcal{P}_{\mathcal{M}})\mathcal{P}_{\mathcal{N}}\|_2 .
\]

 Canonical angles therefore provide a natural way to quantify the error between an exact singular subspace and its randomized approximation when these have the same dimension. In particular, in the analysis below we will use the largest principal angle to measure the deviation between the exact and approximate dominant left singular subspaces.

Throughout this section, following the notation and hypotheses in Theorem~\ref{ThmRRF},
we assume that, given $r$, the singular values of $\mat{A}$ are such that $\sigma_r > \sigma_{r+1}$ and that the matrix $\mat{\Omega}_1$ is full rank. Moreover, we denote by $\widehat \theta_1,\ldots,\widehat\theta_r$ the canonical angles between the subspaces spanned by $\text{Range}(\mat{U}_r)$ and $\text{Range}(\widehat{\mat{U}})$. 
\begin{lemma}\label{lemma_sin}{\rm
Let $\mat{U}_r\in\mathbb{R}^{m\times r}$ collect the $r$ dominant left singular vectors of $\mat{A}$, and $\widehat{\mat{U}}\in\mathbb{R}^{m\times r}$ be 
the basis computed by Algorithm~\ref{range_finder_SI} with sketching matrix $\mat{\Omega}$ and parameters $r,p,q$.
With the hypotheses and notation of Theorem~\ref{ThmRRF} it holds that 
\begin{equation}\label{eq:sin_hat}
    \max_{i=1,\ldots,r}\sin(\widehat\theta_i)\leq \frac{\gamma_r^{2q+1}}{1-\gamma_r} \| \mat{\Omega}_2 \mat{\Omega}_1^{\dagger} \|_2,
\end{equation}
where the $\widehat \theta_i$s are the canonical angles between $\text{Range}(\mat{U}_r)$ and $\text{Range}(\widehat{\mat{U}})$.
}
\end{lemma}
\begin{proof}
The proof directly comes from \cite[Theorem $4$]{Saibaba2019}. 
\end{proof}

We are now ready to bound the distance between the exact leverage scores and the ones computed by adopting RRF. 

\begin{theorem}\label{teo:lev_scores_approx}
    {\rm Under the assumptions of Lemma~\ref{lemma_sin}, let $\ell^{(r)}_i$ and $\widehat{\ell}^{(r)}_i$ 
    be defined as in~\eqref{lev_scores_Uk} and \eqref{lev_scores_Uk_approx}, 
    respectively. Then, the following bound holds
\begin{equation}
| \ell^{(r)}_i - \widehat{\ell}^{(r)}_i | \leq        \frac{\gamma_r^{2q+1}}{1-\gamma_r} \| \mat{\Omega}_2 \mat{\Omega}_1^{\dagger} \|_2,
    \quad \text{for all }  i = 1,\dots,m.
\end{equation}
}
\end{theorem}
\begin{proof}
For all $i = 1,\dots,m$ we have
    \begin{align*}
        | \ell^{(r)}_i - \hat{\ell}^{(r)}_i | &= |\| e_i^\top\mat{U}_{r} \|_2^2 - \| e_i^\top\widehat{\mat{U}} \|_2^2| = |e_i^\top ({\mat{U}_{r}\mat{U}_{r}^\top} - \widehat{\mat{U}}\widehat{\mat{U}}^\top) e_i | \\
        &\leq |\lambda_{\mathrm{max}} ({\mat{U}_{r}\mat{U}_{r}^\top} - \widehat{\mat{U}}\widehat{\mat{U}}^\top)| =\|{\mat{U}_{r}\mat{U}_{r}^\top} - \widehat{\mat{U}}\widehat{\mat{U}}^\top\|_2= \max_{j = 1, \dots, r}{\sin{\widehat \theta_j}} = \sin{\widehat \theta_r},
    \end{align*}
    where we just used that $e_i^\top ({\mat{U}_{r}\mat{U}_{r}^\top} - \widehat{\mat{U}}\widehat{\mat{U}}^\top) e_i$ is a Rayleigh quotient involving the symmetric matrix ${\mat{U}_{r}\mat{U}_{r}^\top} - \widehat{\mat{U}}\widehat{\mat{U}}^\top$ and that the latter is the difference between the orthogonal projectors onto $\text{Range}(\mat{U}_{r})$ and  $\text{Range}(\widehat{\mat{U}})$. Further bounding $\sin{\widehat \theta_r}$ by~\eqref{eq:sin_hat} gives the first result. 
\end{proof}

The proof of Theorem~\ref{teo:lev_scores_approx} already shows the difficulties one would meet when trying to use the matrix $\mat{Q}\in\mathbb{R}^{m\times (r+p)}$ computed in line~\ref{alg:QR} of Algorithm~\ref{range_finder_SI} in place of $\widehat{\mat{U}}\in\mathbb{R}^{m\times r}$. Indeed, the former spans a subspace of dimension $r+p$ so that $\|\mat{U}_r\mat{U}_r^\top-\mat{QQ}^\top\|_2$ can no longer be expressed in terms of canonical angles. Moreover,
since $\mat{Q}$ has orthonormal columns, $\sum_{i=1}^m \|e_i^\top\mat{Q}\|_2^2 = \|\mat{Q}\|_F^2 = r+p$, whereas $\sum_{i=1}^m \ell_i^{(r)} = r$. Therefore, the differences $\|e_i^\top\mat{Q}\|_2^2 - \ell_i^{(r)}$ always sum up to $p$, even when $\text{Range}(\mat{U}_r)\subseteq\text{Range}(\mat{Q})$, i.e., when all the canonical angles between the two subspaces are zero. In this case, such differences amount to the leverage scores of the $p$ additional directions spanned by $\mat{Q}$, which do not vanish as the number of power iterations $q$ grows. For instance, if one of these directions is a canonical vector $e_j$ orthogonal to $\text{Range}(\mat{U}_r)$, the error on the $j$-th leverage score is equal to one.
This is not just a theoretical issue but it may cause the leverage score approximations given by $\mat{Q}$ to be rather poor in practice; see Section~\ref{Coherence estimation via RRF}.

Theorem~\ref{teo:lev_scores_approx} can also be employed to easily bound 
$ |\mu_r - \widehat{\mu}_r|$ as shown next.

\begin{corollary}\label{cor:coherence_approx}
{\rm
    Under the assumptions and notation of Theorem~\ref{teo:lev_scores_approx}, let $\mu_r$ and $\widehat{\mu}_r$ 
    be defined as in~\eqref{lev_scores_Uk} and \eqref{lev_scores_Uk_approx}, 
     respectively. Then, the following bound holds
\begin{equation}\label{eq:bound_coherence}
    |\mu_r - \widehat{\mu}_r| \leq \frac{\gamma_r^{2q+1}}{1-\gamma_r} \| \mat{\Omega}_2 \mat{\Omega}_1^{\dagger} \|_2.
\end{equation}
}
\end{corollary}
\begin{proof}
  The result simply comes from observing that
      $$  |\mu_r - \widehat{\mu}_r| = \left|\max_{i=1,\dots,m} \ell^{(r)}_i - \max_{i=1,\dots,m} \widehat{\ell}^{(r)}_i\right| \leq \max_{i=1,\dots,m} |\ell^{(r)}_i - \widehat{\ell}^{(r)}_i|, $$
and then applying  Theorem~\ref{teo:lev_scores_approx}. 
\end{proof}

All the bounds derived above involve the factor $\|\mat{\Omega}_2 \mat{\Omega}_1^\dagger \|_2 = \|(\mat{V}_2^\top \mat{\Omega}) (\mat{V}_1^\top\mat{\Omega})^\dagger \|_2$ which
measures the alignment between the sketching matrix $\mat{\Omega}$ and the dominant right singular subspace. When $p=0$, $\|\mat{\Omega}_2 \mat{\Omega}_1^{-1}\|_2$ is the tangent of the largest canonical angle between $\mat{V}_1$ and $\mat{\Omega}$, while for $p>0$, $\|\mat{\Omega}_2 \mat{\Omega}_1^\dagger \|_2$ is an upper bound for it; see, e.g.,~\cite{ZhuKnyazev2013}.
Hence, this factor is small when $\mat{\Omega}$ has a large overlap with the target singular subspace, while it becomes large when the two subspaces are nearly orthogonal. 

For a Gaussian sketching $\mat{\Omega}$, $\|\mat{\Omega}_2 \mat{\Omega}_1^\dagger \|_2$ is typically moderate and its effect is further reduced by the singular value ratio $\gamma_r$ appearing in the error bounds. In particular, increasing the number of power iterations $q$ leads to a progressively smaller contribution from this term, provided that there is a sufficient separation between $\sigma_r$ and $\sigma_{r+1}$. Thus, the convergence of the randomized subspace approximation is mainly governed by the decay of the relevant singular value ratios as the number of power iterations increases.

In the standard Gaussian case, the previous error bounds can be converted into probabilistic bounds by controlling the factor
$\|\mat{\Omega}_2\mat{\Omega}_1^\dagger\|_2$. In particular, let $\mat{\Omega} \in \mathbb{R}^{n\times(r+p)}$ be a standard Gaussian random matrix, where $p \geq 0$ denotes the oversampling parameter. By~\cite[Theorem~5.8]{Gu2015}, for any
$0 < \varepsilon < 1$,
\[
\left\|\mat{\Omega}_2\mat{\Omega}_1^\dagger\right\|_2
\leq C_\varepsilon
\]
with probability at least $1-\varepsilon$, where
\[
C_\varepsilon
=
\frac{e\sqrt{r+p}}{p+1}
\left(\frac{2}{\varepsilon}\right)^{\frac{1}{p+1}}
\left(
\sqrt{n-r}+\sqrt{r+p}
+\sqrt{2\log\frac{2}{\varepsilon}}
\right).
\]
Consequently, substituting this estimate into the deterministic bounds yields a probabilistic error bound for the randomized approximation. This shows that, for a Gaussian matrix, the approximation error decreases geometrically with the number of power iterations, with the convergence rate determined by the singular value ratio $\gamma_r$, while $C_\varepsilon$ controls the probabilistic dependence on the matrix dimensions, the oversampling parameter, and the failure probability.

\section{Lewis Weights Approximation via RRF}
Lewis weights can be seen as a generalization of leverage scores to the case of $\ell_h$ sampling.  Originally introduced by Lewis~\cite{Lewis1978} in the context of $\ell_h$ approximation, they have subsequently found applications in randomized matrix algorithms, including row sampling for matrix approximation, regression, and low-rank approximation (see, e.g.,~\cite{Cohen2015,Clarkson2017}).
We next recall their definition and discuss the main properties that are relevant to our analysis.

\begin{definition}[Lewis weights]
Let $\mat{A} \in \R^{m \times n}$ and $\mat{A} = \mat{U} \mat{\Sigma} \mat{V}^\top$ be its SVD decomposition. Then, the Lewis weights are defined implicitly by
\[
w_i = \left( e_i^\top\mat{U} (\mat{U}^\top \mat{W}^{1-2/h} \mat{U})^{-1} \mat{U}^\top e_i \right)^{h/2}, \quad i = 1,\dots,m,
\]
where $\mat{W} = \mathrm{diag}(w_1,\dots,w_m)$.
\end{definition}

Intuitively, Lewis weights quantify the contribution of each row to the geometry of the underlying column space. Compared with uniform sampling, they assign larger probabilities to rows that carry more information, thereby producing sampling distributions that preserve the essential spectral properties of the matrix with significantly fewer samples. It is also worth noticing that for the Euclidean norm ($h=2$), Lewis weights coincide with the statistical leverage scores~\eqref{def_leveragescores}.

We are interested in approximating the Lewis weights of the subspace spanned by the first $r$ left singular vectors of $\mat{A}$ by means of the approximation obtained via Algorithm~\ref{range_finder_SI}. In particular, following a notation similar to that adopted in Section~\ref{Leverage Scores and Coherence Estimation via RRF}, we aim to investigate how
\begin{equation}\label{lewis_weights_Uk}
w_i^{(r)} \vcentcolon = \left( e_i^\top\mat{U}_{r} (\mat{U}^\top_{r} \mat{W}^{1-2/h} \mat{U}_{r})^{-1} \mat{U}_{r}^\top e_i \right)^{h/2}, \quad i = 1,\dots,m,\; \mat{W}=\text{diag}(w_1^{(r)},\ldots,w_m^{(r)}),
\end{equation}
are approximated by
\begin{equation}\label{lewis_weights_Uk_approx}
\widehat{w}_i^{(r)} = \left( e_i^\top\widehat{\mat{U}} (\widehat{\mat{U}}^\top \widehat{\mat{W}}^{1-2/h} \widehat{\mat{U}})^{-1} \widehat{\mat{U}}^\top e_i \right)^{h/2}, \quad i = 1,\dots,m,\; \widehat{\mat{W}}=\text{diag}(\widehat{w}_1^{(r)},\ldots,\widehat{w}_m^{(r)}),
\end{equation}
where, as always, $\widehat{\mat{U}}\in\mathbb{R}^{m\times r}$ 
is the basis computed by Algorithm~\ref{range_finder_SI} with sketching matrix $\mat{\Omega}$ and parameters $r,p,q$.

To this end, we first need the following lemma.

\begin{lemma}
\label{lemma:mult_cond_can_angles}
Let $\mathcal{X}, \mathcal{Y} \subset \mathbb{R}^m$ be two linear subspaces with $\dim(\mathcal{X}) = \dim(\mathcal{Y}) = k$. Let $\mat{D} \in \mathbb{R}^{m \times m}$ be a positive definite diagonal matrix $\mat{D} = \text{diag}(d_1, \dots, d_m)$, namely $d_i > 0$ for all $i = 1, \dots, m$. 

If $\theta_{\max}(\mathcal{X}, \mathcal{Y})$ and $\theta_{\max}(\mat{D}\mathcal{X}, \mat{D}\mathcal{Y})$ denote the largest canonical angles of the original and scaled pairs of subspaces respectively, then:
\begin{equation}
\sin(\theta_{\max}(\mat{D}\mathcal{X}, \mat{D}\mathcal{Y})) \leq \kappa_2(\mat{D}) \cdot \sin(\theta_{\max}(\mathcal{X}, \mathcal{Y})),
\end{equation}
where $\kappa_2(\mat{D}) = \|\mat{D}\|_2 \|\mat{D}^{-1}\|_2 = \frac{\max_i(d_i)}{\min_i(d_i)}$ is the spectral condition number of $\mat{D}$.
\end{lemma}

\begin{proof}
By the geometric characterization of canonical angles, the sine of the largest canonical angle between two subspaces of equal dimension is exactly equal to the directional gap distance from the unit sphere of the first subspace to the second subspace (see, e.g., \cite{BjoG73})
\begin{equation}\label{eq:var_def}
\sin(\theta_{\max}(\mat{D}\mathcal{X}, \mat{D}\mathcal{Y})) = \sup_{\substack{\tilde{x} \in \mat{D}\mathcal{X} \\ \|\tilde{x}\|_2 = 1}} \inf_{\tilde{y} \in \mat{D}\mathcal{Y}} \|\tilde{x} - \tilde{y}\|_2.
\end{equation}
Indeed, $\inf_{\tilde{y} \in \mat{D}\mathcal{Y}} \|\tilde{x} - \tilde{y}\|_2 = \|(\mat{I} - \mathcal{P}_{\mat{D}\mathcal{Y}})\tilde{x}\|_2$, so that the right-hand side of \eqref{eq:var_def} equals $\|(\mat{I} - \mathcal{P}_{\mat{D}\mathcal{Y}})\mathcal{P}_{\mat{D}\mathcal{X}}\|_2 = \sin(\theta_{\max}(\mat{D}\mathcal{X}, \mat{D}\mathcal{Y}))$.

Let $\tilde{x}$ be an arbitrary unit vector in $\mat{D}\mathcal{X}$ ($\|\tilde{x}\|_2 = 1$). Since $\mat{D}$ is non-singular, there exists a unique vector $x \in \mathcal{X}$ such that $\tilde{x} = \mat{D}x$. Using the properties of the spectral norm, we upper-bound the norm of the original vector $x$:
\[
1 = \|\tilde{x}\|_2 = \|\mat{D}x\|_2 \geq \sigma_{\min}(\mat{D})\|x\|_2 \implies \|x\|_2 \leq \frac{1}{\sigma_{\min}(\mat{D})} = \|\mat{D}^{-1}\|_2.
\]
By evaluating equation \eqref{eq:var_def} on the unperturbed subspaces $\mathcal{X}$ and $\mathcal{Y}$, for our specific vector $x \in \mathcal{X}$, there exists a vector $y \in \mathcal{Y}$ that satisfies the optimal distance bound scaled by the norm of $x$:
\begin{equation}\label{eq:orig_dist}
\|x - y\|_2 \leq \sin(\theta_{\max}(\mathcal{X}, \mathcal{Y})) \cdot \|x\|_2 \leq \sin(\theta_{\max}(\mathcal{X}, \mathcal{Y})) \cdot \|\mat{D}^{-1}\|_2.
\end{equation}
Now, construct a corresponding vector in the transformed space by mapping $y$ under $\mat{D}$, such that $\tilde{y} = \mat{D}y \in \mat{D}\mathcal{Y}$. Since $\tilde{y}$ belongs to $\mat{D}\mathcal{Y}$, the infimum in \eqref{eq:var_def} is bounded above by the distance to this specific choice of $\tilde{y}$:
\[
\inf_{\tilde{y}' \in \mat{D}\mathcal{Y}} \|\tilde{x} - \tilde{y}'\|_2 \leq \|\tilde{x} - \tilde{y}\|_2 = \|\mat{D}x - \mat{D}y\|_2 = \|\mat{D}(x - y)\|_2.
\]
And we have
\[
\|\mat{D}(x - y)\|_2 \leq \|\mat{D}\|_2 \cdot \|x - y\|_2.
\]
Substituting the distance inequality from \eqref{eq:orig_dist} into the expression, we obtain:
\[
\inf_{\tilde{y}' \in \mat{D}\mathcal{Y}} \|\tilde{x} - \tilde{y}'\|_2 \leq \|\mat{D}\|_2 \cdot \|\mat{D}^{-1}\|_2 \cdot \sin(\theta_{\max}(\mathcal{X}, \mathcal{Y})) = \kappa_2(\mat{D}) \cdot \sin(\theta_{\max}(\mathcal{X}, \mathcal{Y})).
\]
Since this upper bound is uniform and does not depend on the specific choice of $\tilde{x}$, it holds when taking the supremum over all unit vectors $\tilde{x} \in \mat{D}\mathcal{X}$:
\[
\sin(\theta_{\max}(\mat{D}\mathcal{X}, \mat{D}\mathcal{Y})) = \sup_{\substack{\tilde{x} \in \mat{D}\mathcal{X} \\ \|\tilde{x}\|_2 = 1}} \inf_{\tilde{y}' \in \mat{D}\mathcal{Y}} \|\tilde{x} - \tilde{y}'\|_2 \leq \kappa_2(\mat{D}) \cdot \sin(\theta_{\max}(\mathcal{X}, \mathcal{Y})).
\]
This completes the proof.
\end{proof}

The logarithmic distance provides a natural measure of discrepancy between positive vectors, as it quantifies relative multiplicative perturbations rather than absolute errors. This is particularly suitable for Lewis weights, which are positive quantities and are typically compared up to relative approximation factors. Moreover, this metric is closely related to the analysis of Lewis weight maps, for which a contraction property has been established in~\cite{Cohen2015}. We exploit this property in our analysis to characterize the perturbation of Lewis weights induced by the approximation of the dominant singular subspace.

\begin{definition}[Logarithmic distance]
We define the logarithmic distance between two entry-wise positive vectors $w, \widehat{w} \in \R^m$ as follows:
\[
d_{\log}(w,\widehat w)
\vcentcolon=
\max_{1\leq i\leq m}
\left|\log\frac{\widehat w_i}{w_i}\right|.
\]
\end{definition}

\begin{theorem}[Stability of approximated Lewis weights]
Let $w_i^{(r)}$ and $\widehat{w}_i^{(r)}$ be defined as in \eqref{lewis_weights_Uk}--\eqref{lewis_weights_Uk_approx}, and assume that $1 \leq h < 4$.
Then, there exists $\bar{q} \in \N$ such that for $q \ge \bar{q}$, it holds
\begin{equation}
    d_{\log}(w^{(r)}, \widehat{w}^{(r)}) \le \frac{h}{2}\,\frac{E_q}{(1-\delta)(w_{\mathrm{min}}^{(r)} - E_q)},
\end{equation}
where
\[
E_q \vcentcolon = \kappa_2(\mat{W}^{1/2-1/h}) \frac{\gamma_r^{2q+1}}{1-\gamma_r} \| \Omega_2 \Omega_1^{\dagger} \|_2,
\]
and $\delta = \left| \frac{h-2}{2} \right| \in [0,1)$ is the contraction factor of the Lewis weight map.
\end{theorem}

\begin{proof}
Let us define $\alpha \vcentcolon = \frac{1}{2} - \frac{1}{h}$ and, for a matrix $\mat{X}$ with orthonormal columns and $x \in \R^m_{>0}$,
\[
T_{\mat{X}}(x)_i \vcentcolon = \left( e_i^\top \mat{X} \big(\mat{X}^\top \operatorname{diag}(x)^{1-2/h} \mat{X}\big)^{-1} \mat{X}^\top e_i \right)^{h/2}, \qquad i=1,\dots,m,
\]
so that, by definition, we can write the Lewis weights as
\[
w^{(r)} = T_{\mat{U}_r}(w^{(r)}) \qquad \widehat{w}^{(r)} = T_{\widehat{\mat{U}}}(\widehat{w}^{(r)}).
\]
Since $1-2/h = 2\alpha$, it holds
\begin{align}\label{eq:T_lev}
T_{\mat{X}}(x)_i =&\; \left(  e_i^\top\mat{X}(\mat{X}^\top\operatorname{diag}(x)^\alpha\operatorname{diag}(x)^\alpha \mat{X})^{-1}\mat{X}^\top e_i \right)^{h/2}\notag\\
=&\;\left(  e_i^\top\operatorname{diag}(x)^{-\alpha}\operatorname{diag}(x)^\alpha\mat{X}(\mat{X}^\top\operatorname{diag}(x)^\alpha\operatorname{diag}(x)^\alpha \mat{X})^{-1}\mat{X}^\top \operatorname{diag}(x)^{\alpha}\operatorname{diag}(x)^{-\alpha} e_i \right)^{h/2}\notag\\
=&\;\left(  x_i^{-2\alpha}e_i^\top\operatorname{diag}(x)^\alpha\mat{X}(\mat{X}^\top\operatorname{diag}(x)^\alpha\operatorname{diag}(x)^\alpha \mat{X})^{-1}\mat{X}^\top \operatorname{diag}(x)^\alpha e_i \right)^{h/2}\notag\\
=&\;\left( x_i^{-2\alpha}\, e_i^\top \mathcal{P}_{\operatorname{diag}(x)^\alpha \mat{X}}\, e_i \right)^{h/2},
\end{align}
where $\mathcal{P}_{\operatorname{diag}(x)^\alpha \mat{X}}$ is the orthogonal projector onto $\text{Range}(\operatorname{diag}(x)^\alpha \mat{X})$. In particular, at the fixed point, $w_i^{(r)} = e_i^\top \mathcal{P}_{\mat{W}^\alpha \mat{U}_r} e_i$, the Lewis weights are the leverage scores of $\mat{W}^\alpha \mat{U}_r$.

We have that
\begin{align*}
d_{\log}(w^{(r)}, \widehat{w}^{(r)}) &= d_{\log}(T_{\mat{U}_r}(w^{(r)}), T_{\widehat{\mat{U}}}(\widehat{w}^{(r)})) \\
&\leq d_{\log}(T_{\mat{U}_r}(w^{(r)}), T_{\widehat{\mat{U}}}(w^{(r)})) + d_{\log}(T_{\widehat{\mat{U}}}(w^{(r)}), T_{\widehat{\mat{U}}}(\widehat{w}^{(r)})).
\end{align*}
For $h \in [1,4)$, the map $T_{\mat{X}}$ is multiplicatively contractive in the $\ell_\infty$ distance of the log weights (see Section 3 of~\cite{Cohen2015}). 
Indeed, for symmetric matrices we write $\mat{A} \preceq \mat{B}$ (Loewner order) if $\mat{B}-\mat{A}$ is positive semidefinite, i.e., $v^\top \mat{A} v \le v^\top \mat{B} v$ for all $v$. Let $x,y \in \R^m_{>0}$ with $\mathrm{e}^{-\varepsilon} \le x_i/y_i \le \mathrm{e}^{\varepsilon}$ for all $i$, and set $c \vcentcolon= \mathrm{e}^{2|\alpha|\varepsilon}$. Then $c^{-1} y_i^{2\alpha} \le x_i^{2\alpha} \le c\, y_i^{2\alpha}$ for all $i$, i.e.,
\[
c^{-1}\operatorname{diag}(y)^{2\alpha} \preceq \operatorname{diag}(x)^{2\alpha} \preceq c\,\operatorname{diag}(y)^{2\alpha}.
\]
This ordering is preserved by congruence (apply the definition to the vector $\mat{X}v$), so that the positive definite matrices $\mat{A}_x \vcentcolon= \mat{X}^\top\operatorname{diag}(x)^{2\alpha}\mat{X}$ and $\mat{A}_y \vcentcolon= \mat{X}^\top\operatorname{diag}(y)^{2\alpha}\mat{X}$ satisfy $c^{-1}\mat{A}_y \preceq \mat{A}_x \preceq c\,\mat{A}_y$. Moreover, inversion reverses the ordering of positive definite matrices: $\mat{A} \preceq \mat{B}$ is equivalent to $\mat{B}^{-1} \preceq \mat{A}^{-1}$. Therefore $c^{-1}\mat{A}_y^{-1} \preceq \mat{A}_x^{-1} \preceq c\,\mat{A}_y^{-1}$ and, testing with $v = \mat{X}^\top e_i$ and recalling that $T_{\mat{X}}(x)_i = (e_i^\top\mat{X}\mat{A}_x^{-1}\mat{X}^\top e_i)^{h/2}$ since $2\alpha = 1-2/h$,
\[
\mathrm{e}^{-h|\alpha|\varepsilon} = c^{-h/2} \le \frac{T_{\mat{X}}(x)_i}{T_{\mat{X}}(y)_i} \le c^{h/2} = \mathrm{e}^{h|\alpha|\varepsilon},
\qquad h|\alpha| = \left|\tfrac{h-2}{2}\right| = \delta.
\]
Choosing $\varepsilon = d_{\log}(x,y)$ and taking the maximum over $i$ of the logarithm of the ratio, we get
\[
d_{\log}(T_{\widehat{\mat{U}}}(x), T_{\widehat{\mat{U}}}(y)) \le \delta\, d_{\log}(x, y), \quad \text{for all } x,y \in \R^m_{>0}.
\]
Now, we fix an index $i \in \{1,\dots,m\}$. By \eqref{eq:T_lev} with $x = w^{(r)}$, the factor $(w_i^{(r)})^{-2\alpha}$ cancels out and
\begin{align*}
\left| \log\frac{T_{\mat{U}_r}(w^{(r)})_i}{T_{\widehat{\mat{U}}}(w^{(r)})_i} \right|
= \frac{h}{2} \left| \log\frac{e_i^\top \mathcal{P}_{\mat{W}^\alpha \mat{U}_r}e_i}{e_i^\top \mathcal{P}_{\mat{W}^\alpha \widehat{\mat{U}}}e_i} \right|
&\leq \frac{h}{2}\,\frac{| e_i^\top \left( \mathcal{P}_{\mat{W}^\alpha \mat{U}_r} - \mathcal{P}_{\mat{W}^\alpha \widehat{\mat{U}}} \right) e_i|}{\min\{ e_i^\top \mathcal{P}_{\mat{W}^\alpha \mat{U}_r} e_i,  e_i^\top \mathcal{P}_{\mat{W}^\alpha \widehat{\mat{U}}} e_i \}} \\
&\le \frac{h}{2}\,\frac{\| \mathcal{P}_{\mat{W}^\alpha \mat{U}_r} - \mathcal{P}_{\mat{W}^\alpha \widehat{\mat{U}}} \|_2}{\min\{ w_i^{(r)},  z_i \}},
\end{align*}
where $z_i \vcentcolon = e_i^\top \mathcal{P}_{\mat{W}^\alpha \widehat{\mat{U}}} e_i$.\\
By Lemma~\ref{lemma:mult_cond_can_angles} and Lemma~\ref{lemma_sin}
we have
\[
\| \mathcal{P}_{\mat{W}^\alpha \mat{U}_r} - \mathcal{P}_{\mat{W}^\alpha \widehat{\mat{U}}} \|_2 \le \kappa_2(\mat{W}^\alpha) \| \mathcal{P}_{\mat{U}_r} - \mathcal{P}_{\widehat{\mat{U}}} \|_2 \leq E_q.
\]
In addition, since $z_i = w_i^{(r)} - e_i^\top ( \mathcal{P}_{\mat{W}^\alpha \mat{U}_r} - \mathcal{P}_{\mat{W}^\alpha \widehat{\mat{U}}} ) e_i \ge w_i^{(r)} - E_q$,
\[
\min\{ w_i^{(r)},  z_i \} \ge w_{\mathrm{min}}^{(r)} - E_q.
\]
Since $E_q \to 0$ as $q \to +\infty$, there exists $\bar{q} \in \N$ such that $E_q < w_{\mathrm{min}}^{(r)}$ for $q \ge \bar{q}$. Therefore,
\[
\left| \log\frac{T_{\mat{U}_r}(w^{(r)})_i}{T_{\widehat{\mat{U}}}(w^{(r)})_i} \right| \le \frac{h}{2}\,\frac{E_q}{w_{\mathrm{min}}^{(r)} - E_q},
\]
and taking the maximum over $i$,
\[
d_{\log}(T_{\mat{U}_r}(w^{(r)}), T_{\widehat{\mat{U}}}(w^{(r)})) \le \frac{h}{2}\,\frac{E_q}{w_{\mathrm{min}}^{(r)} - E_q}, \quad \forall q \ge \bar{q}.
\]
Combining all bounds we get $d_{\log}(w^{(r)}, \widehat{w}^{(r)}) \le \frac{h}{2}\frac{E_q}{w_{\mathrm{min}}^{(r)} - E_q} + \delta\, d_{\log}(w^{(r)}, \widehat{w}^{(r)})$, which yields the claimed result.
\end{proof}

In the Gaussian case, a probabilistic bound can be obtained exactly as in the previous section. In particular, by applying the probabilistic estimate for $\|\mat{\Omega}_2\mat{\Omega}_1^\dagger\|_2$, we obtain a bound that depends on the exact constant defined there.

\section{Numerical Experiments}

In this section, we present a collection of numerical experiments designed to assess the actual effectiveness of RRF in computing reliable approximations to the leverage scores, coherence, and Lewis weights of a given matrix. The goal of these experiments is to evaluate the quality of the approximations obtained from low-dimensional randomized subspaces, as well as the robustness of the approximation with respect to the target rank $r$, the oversampling parameter $p$, and the number of power iterations $q$. In particular, we compare the estimated measures with the exact ones computed from the standard singular value decomposition, analyzing both the approximation accuracy and the computational advantages of the randomized procedure. Different classes of matrices are considered in order to study the behavior of the method under varying spectral decay and coherence patterns. All experiments were performed in MATLAB on a standard workstation environment.

\subsection{Coherence estimation via RRF}\label{Coherence estimation via RRF}
In the first experiment, we analyze the accuracy of RRF in estimating the coherence of a low-dimensional subspace. In particular, we consider the subspace generated by the first $r=10$ left singular vectors of a matrix $\mat{A} \in \mathbb{R}^{m \times n}$, $m=10\,000$, $n=1\,000$, constructed as
\[
\mat{A} = \mat{I}_m \mat{\Sigma} \mat{V}^{\top},
\]
where $\mat{I}_m$ denotes the $m \times m$ identity matrix, $\mat{\Sigma}\in\mathbb{R}^{m\times n}$ is a diagonal matrix whose diagonal entries decay exponentially from $e^{-1}$ to $e^{-30}$, and $\mat{V}\in\mathbb{R}^{n\times n}$ is obtained by orthonormalizing a random matrix whose entries are independently sampled from a standard normal distribution.
By construction, the first $r$ left singular vectors coincide with the first $r$ canonical basis vectors, implying that the exact coherence of the associated subspace is maximal, namely $\mu_r = 1$.

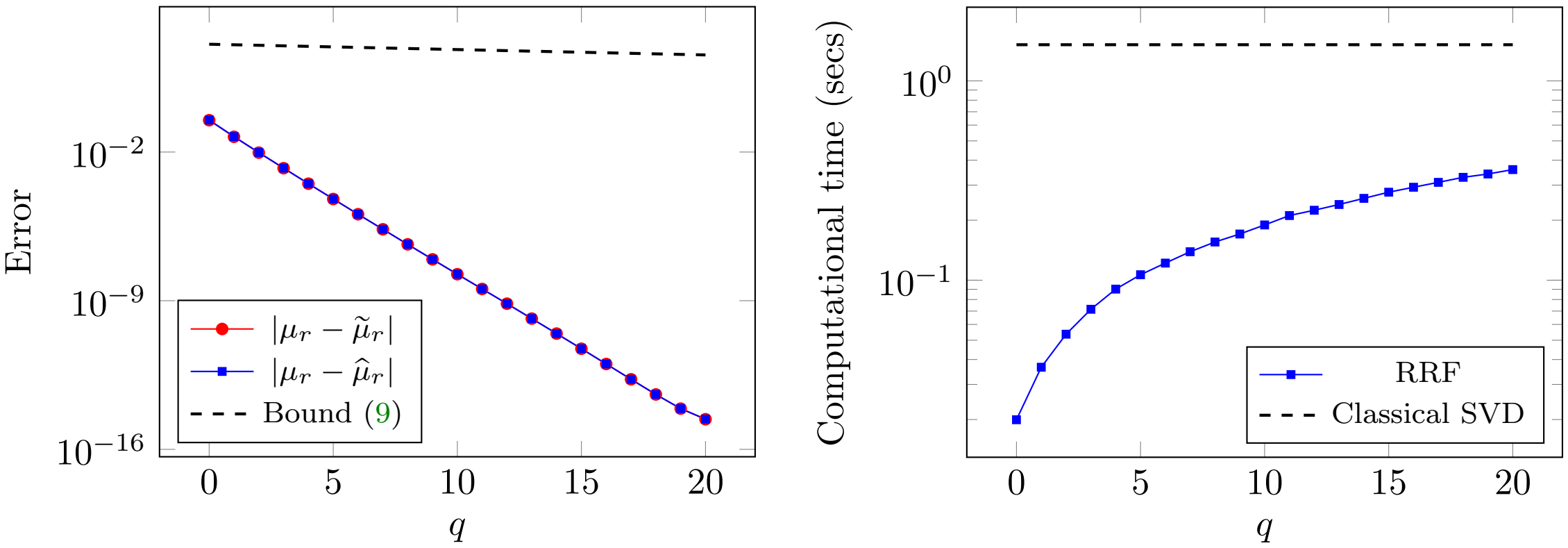
\begin{figure}[t]
\centering

\begin{minipage}{0.49\textwidth}
\centering
\begin{tikzpicture}
\begin{semilogyaxis}[
width=.98\linewidth,
height=.30\textheight,
xlabel={$q$},
ylabel={Error},
legend pos=south west,
legend style={font=\footnotesize},   
]

\addplot[
mark=*,
red,
solid,
mark size=1.5pt
]
table[x=q,y=errHat]                                  
{./data/coherence_ex1_trunc_vs_full.txt};             

\addplot[                                             
mark=square*,
blue,
solid,
mark size=1pt
]
table[x=q,y=errBar]
{./data/coherence_ex1_trunc_vs_full.txt};

\addplot[
black,
dashed,
thick
]
table[x=q,y=bound]                                    
{./data/coherence_ex1_trunc_vs_full.txt};             

\legend{$|\mu_r-\widetilde{\mu}_r|$, $|\mu_r-\widehat{\mu}_r|$, Bound~\eqref{eq:bound_coherence}}   

\end{semilogyaxis}
\end{tikzpicture}
\end{minipage}
\hfill
\begin{minipage}{0.49\textwidth}
\centering
\begin{tikzpicture}
\begin{semilogyaxis}[
width=.98\linewidth,
height=.30\textheight,
xlabel={$q$},
ylabel={Computational time (secs)},
legend pos=south east,
]

\addplot[
mark=square*,
blue,
solid,
mark size=1pt
]
table[x=q,y=timeRSVD]                                 
{./data/coherence_ex1_trunc_vs_full.txt};             

\addplot[
black,
dashed,
thick
]
table[x=q,y=timeSVD]                                  
{./data/coherence_ex1_trunc_vs_full.txt};             

\legend{\footnotesize RRF, \footnotesize Classical SVD}

\end{semilogyaxis}
\end{tikzpicture}
\end{minipage}

\caption{
Coherence estimation via RRF.
Left: errors $|\mu_r-\widetilde{\mu}_r|$ (basis $\mat{Q}$ with $r+p$ columns) and $|\mu_r-\widehat{\mu}_r|$ (truncated basis $\widehat{\mat{U}}$ with $r$ columns), along with the bound of Corollary~\ref{cor:coherence_approx}, versus the power iteration parameter $q$.
Right: computational time comparison between the randomized estimator and the classical SVD approach.
The results are averaged over $100$ runs.
}
\label{fig1}
\end{figure}

We approximate the coherence through Algorithm~\ref{range_finder_SI} with $r=10$, $p=5$, a Gaussian $\mat{\Omega}\in\mathbb{R}^{n\times (r+p)}$, and varying the number of power iteration parameter $q$ from $0$ to $20$.
In addition, to assess the quality of $\widehat{\mu}_r$ in~\eqref{lev_scores_Uk_approx}, in this example we also compute 
\[
\widetilde{\mu}_r \vcentcolon= \max_{i=1,\dots,m}\|e_i^\top\mat{Q}\|_2^2,
\]
where $\mat{Q}\in\mathbb{R}^{m\times(r+p)}$ is the basis constructed in line~\ref{alg:QR} of Algorithm~\ref{range_finder_SI}, before the truncation step.
Figure~\ref{fig1} (left) reports the approximation errors $|\mu_r - \widetilde{\mu}_r|$ and $|\mu_r - \widehat{\mu}_r|$, along with the bound of Corollary~\ref{cor:coherence_approx}, which holds for the truncated basis only, as functions of $q$.
Figure~\ref{fig1} (right) compares the computational time required by RRF with the time needed to compute the exact coherence via the classical singular value decomposition. All reported quantities are averaged over $100$ independent runs.

In this example, the two estimators $\widehat{\mu}_r$ and $\widetilde{\mu}_r$ attain almost identical errors. This is not in contrast with the discussion in Section~\ref{Leverage Scores and Coherence Estimation via RRF}, but it is rather a consequence of the particular structure of $\mat{A}$. Indeed, as $q$ increases, $\text{Range}(\mat{Q})$ tends to the dominant $(r+p)$-dimensional left singular subspace of $\mat{A}$, so that $\widetilde{\mu}_r$ tends to
\[
\mu_{r+p} \vcentcolon= \max_{i=1,\dots,m}\|e_i^\top\mat{U}_{r+p}\|_2^2,
\]
i.e., to the coherence of the dominant $(r+p)$-dimensional subspace, and not to $\mu_r$. Here, $\mat{U}_{r+p}$ collects the first $r+p$ canonical basis vectors, so that $\mu_{r+p} = \mu_r = 1$. Notice, however, that the individual leverage scores are not well approximated by $\mat{Q}$. Indeed, in this example $\mat{U}_{r+p}=[e_1,\dots,e_{r+p}]$ and, since $\sigma_{r+p}>\sigma_{r+p+1}$, $\mathrm{Range}(\mat{Q})$ tends to $\mathrm{Range}(\mat{U}_{r+p})$ as $q\to\infty$. Hence, for $i=r+1,\dots,r+p$, $\|e_i^\top\mat{Q}\|_2^2$ tends to $\|e_i^\top\mat{U}_{r+p}\|_2^2=1$, whereas $\ell_i^{(r)}=\|e_i^\top\mat{U}_r\|_2^2=0$. This is precisely the worst-case scenario described in Section~\ref{Leverage Scores and Coherence Estimation via RRF}, where the $p$ additional directions spanned by $\mat{Q}$ are canonical vectors orthogonal to $\mathrm{Range}(\mat{U}_r)$; the coherence is not affected only because its maximum is attained at the first $r$ rows, where both quantities tend to one.
It is also interesting to notice how $|\mu_r-\widehat{\mu}_r|$ behaves much better than what is predicted by~\eqref{eq:bound_coherence}. Indeed, the large value of $\gamma_r=\sigma_{r+1}/\sigma_r=0.9714$ of this example makes the latter bound not sharp.

In the next example we consider a matrix characterized by rapidly decaying singular values, with a smaller $\gamma_r $.
We consider a sparse low-rank matrix $\mat{A} \in \mathbb{R}^{m \times n}$,
$m = 300\,000,$ $n = 300$, 
constructed as
\[
\mat{A}
=
\sum_{j = 1}^{10}
\frac{2}{j}\,
\mathbf{x}_j \mathbf{y}_j^\top
+
\sum_{j = 11}^{300}
\frac{1}{j}\,
\mathbf{x}_j \mathbf{y}_j^\top,
\]
where $\mathbf{x}_j \in \mathbb{R}^{m}$, $\mathbf{y}_j \in \mathbb{R}^{n}$
are sparse vectors with random nonnegative entries generated through the MATLAB function {\tt sprand} with density parameter $0.025$.

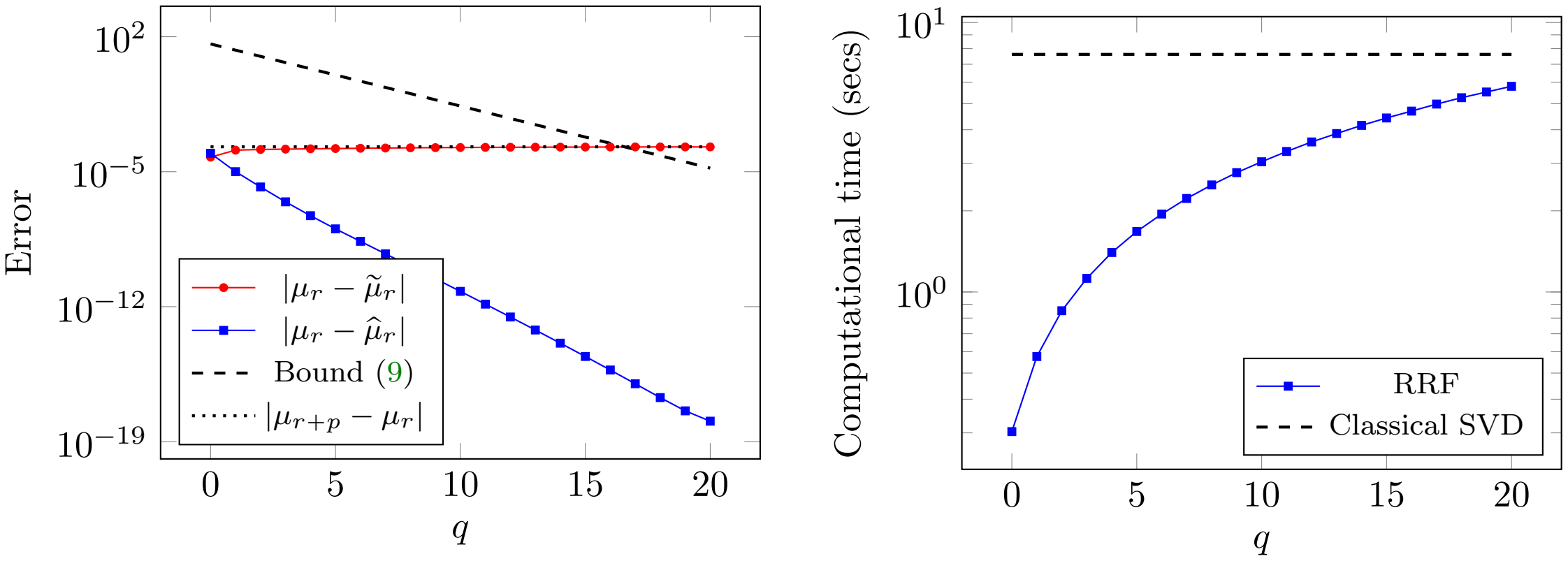
\begin{figure}[t]
\centering

\begin{minipage}{0.49\textwidth}
\centering
\begin{tikzpicture}
\begin{semilogyaxis}[
width=.98\linewidth,
height=.30\textheight,
xlabel={$q$},
ylabel={Error},
legend pos=south west,
legend style={font=\footnotesize},   
]

\addplot[
mark=*,
red,
solid,
mark size=1pt
]
table[x=q,y=errHat]                                  
{./data/coherence_ex2_trunc_vs_full.txt};             

\addplot[                                             
mark=square*,
blue,
solid,
mark size=1pt
]
table[x=q,y=errBar]
{./data/coherence_ex2_trunc_vs_full.txt};

\addplot[
black,
dashed,
thick
]
table[x=q,y=bound]                                    
{./data/coherence_ex2_trunc_vs_full.txt};             

\addplot[                                             
black,
dotted,
thick
]
table[x=q,y=plateau]
{./data/coherence_ex2_trunc_vs_full.txt};

\legend{$|\mu_r-\widetilde{\mu}_r|$, $|\mu_r-\widehat{\mu}_r|$, Bound~\eqref{eq:bound_coherence}, $|\mu_{r+p}-\mu_r|$}   

\end{semilogyaxis}
\end{tikzpicture}
\end{minipage}
\hfill
\begin{minipage}{0.49\textwidth}
\centering
\begin{tikzpicture}
\begin{semilogyaxis}[
width=.98\linewidth,
height=.30\textheight,
xlabel={$q$},
ylabel={Computational time (secs)},
legend pos=south east,
]

\addplot[
mark=square*,
blue,
solid,
mark size=1pt
]
table[x=q,y=timeRSVD]                                 
{./data/coherence_ex2_trunc_vs_full.txt};             

\addplot[
black,
dashed,
thick
]
table[x=q,y=timeSVD]                                  
{./data/coherence_ex2_trunc_vs_full.txt};             

\legend{\footnotesize RRF, \footnotesize Classical SVD}

\end{semilogyaxis}
\end{tikzpicture}
\end{minipage}

\caption{
Coherence estimation via randomized range finder applied to a sparse matrix with rapidly decaying singular values and a spectral gap between $\sigma_{10}$ and $\sigma_{11}$. Parameters: $r=10$, $p=5$.
Left: errors $|\mu_r-\widetilde{\mu}_r|$ (basis $\mat{Q}$ with $r+p$ columns) and $|\mu_r-\widehat{\mu}_r|$ (truncated basis $\widehat{\mat{U}}$ with $r$ columns), bound of Corollary~\ref{cor:coherence_approx}, and limit value $|\mu_{r+p}-\mu_r|$ of the error attained by $\mat{Q}$ (dotted line), versus the power iteration parameter $q$.
Right: computational time comparison between the randomized estimator and the classical SVD approach.
The results are averaged over $100$ runs.
}
\label{fig:fast_decay_coherence}
\end{figure}

By construction, this matrix exhibits a clear gap between the tenth and the eleventh singular values and $\gamma_{10}=\sigma_{11}/\sigma_{10}=0.6902$. Therefore, choosing $r=10$ and $p=5$ yields a particularly favorable setting for the randomized range finder approach. Figure~\ref{fig:fast_decay_coherence} shows that the approximation error obtained with the truncated basis $\widehat{\mat{U}}$ decreases rapidly even for small values of the power iteration parameter $q$, consistently with the theoretical predictions.

The left panel reports the approximation errors $|\mu_r-\widetilde{\mu}_r|$ and $|\mu_r-\widehat{\mu}_r|$, the bound of Corollary~\ref{cor:coherence_approx}, and the quantity $|\mu_{r+p}-\mu_r|$ (dotted line), while the right panel compares the computational time required by the randomized estimator with the classical SVD-based computation of the exact coherence. All reported quantities are averaged over $100$ independent runs.

In contrast with the first experiment, the error attained by the non-truncated basis $\mat{Q}$ stagnates around $|\mu_{r+p}-\mu_r|$, which is of the order of $10^{-5}$ for this matrix, whereas the truncated basis attains errors close to machine precision. This behavior is explained by the analysis of Section~\ref{Leverage Scores and Coherence Estimation via RRF}. As $q$ increases, $\widetilde{\mu}_r$ converges to $\mu_{r+p}$ rather than to $\mu_r$ and, since
\[
\ell_i^{(r+p)} = \ell_i^{(r)} + \|e_i^\top\mat{U}_{:,r+1:r+p}\|_2^2, \qquad i=1,\dots,m,
\]
in general $\mu_{r+p}\ge\mu_r$. Hence, as $q$ increases, the error converges to $|\mu_{r+p}-\mu_r|$ rather than to zero, even though the canonical angles between $\text{Range}(\mat{U}_r)$ and $\text{Range}(\mat{Q})$ go to zero. For small values of $q$ the error may be slightly smaller than this value, since $\text{Range}(\mat{Q})$ has not yet converged to the dominant $(r+p)$-dimensional subspace of $\mat{A}$; however, increasing $q$ does not improve the estimate, as the error approaches $|\mu_{r+p}-\mu_r|$ and stagnates there. In the first experiment this phenomenon was hidden by the structure of $\mat{A}$, for which $\mu_{r+p}=\mu_r$. These results confirm that the truncation step in Algorithm~\ref{range_finder_SI} is necessary to obtain reliable estimates of the coherence and, more in general, of the leverage scores.

The main difference between the two experiments lies in the behavior of the theoretical bound with respect to the spectral separation. In both cases, the randomized estimator based on the truncated basis provides an accurate approximation of the coherence, and the error decreases as the number of power iterations $q$ increases. However, in the first experiment the bound is relatively large for all the considered values of $q$, since the dominant singular subspace and its orthogonal complement are not well separated, resulting in a value of $\gamma_r$ close to one. Consequently, the theoretical estimate decreases slowly, although the actual approximation error exhibits a significantly faster decay.
Conversely, when the two subspaces are more clearly separated, as in the second experiment where $\gamma_r$ is smaller, the theoretical bound becomes much sharper and the decay rate predicted by the analysis is observed in practice. In this regime, the bound correctly predicts the geometric decay of the error, although the actual error decays even faster, with roughly twice the slope. This confirms that the spectral gap plays a crucial role in determining the effectiveness of the randomized estimator and the sharpness of the theoretical guarantee.

\subsection{Row sampling via leverage scores and Lewis weights}
In this subsection, we investigate the approximation quality of RRF in the context of row sampling. In particular, we are going to construct sampling operators upon
the sampling probabilities coming from the approximate leverage scores and Lewis weights given by RRF. 

To compute the Lewis weights, we employ a fixed-point algorithm as proposed in~\cite{Cohen2015}. Given a matrix $\mat{A}$, this procedure generates a sequence of weight vectors that converges to the exact Lewis weights by repeatedly updating the sampling distribution according to the current approximation. In our experiments, the same procedure is also applied to the approximate basis obtained from the randomized range finder, yielding an approximation of the Lewis weights associated with the estimated subspace.
More precisely, we apply a plain fixed-point iteration to~\eqref{lewis_weights_Uk} and~\eqref{lewis_weights_Uk_approx}. The iteration is stopped as soon as the residual norm gets below $10^{-5}$.
The quality of the approximation is then assessed by comparing the resulting sampling distributions and the performance of the corresponding row sampling schemes.

\paragraph{Range Preservation via Row Sampling.}To assess the effectiveness of the proposed sampling strategy, we consider two matrices with markedly different structures.

The first test matrix is a synthetic example designed to exhibit a small number of highly informative rows. More precisely, we generate a matrix $
\mat{A}\in\mathbb{R}^{m\times n}$, $m=10\,000$, $n=1\,000$, whose entries are initially set to zero. We then randomly select $100$ row indices and replace the corresponding rows with independent Gaussian vectors, while all remaining rows contain only low-amplitude Gaussian noise with standard deviation $10^{-3}$. Consequently, the matrix possesses a small subset of rows carrying almost all the relevant information, whereas the remaining rows contribute only weak perturbations. This construction provides a controlled setting in which an effective row sampling strategy is expected to identify the informative rows with high probability.

As real-world benchmark, we employ the Reuters-21578 text collection\footnote{Dataset available at \url{https://archive.ics.uci.edu/dataset/137/reuters+21578}.}. Each document is represented through a bag-of-words model after standard text preprocessing, including tokenization, conversion to lowercase, removal of stop words, and word normalization. The resulting document-term matrix contains one row per document and one column per term. To reduce the dimensionality while preserving the most informative features, we retain only the $5\,000$ most frequently occurring terms, obtaining a sparse matrix $
\mat{A}\in\mathbb{R}^{m\times n}$ with $m=21\,578$ and $n=5\,000$.
This dataset provides a realistic example in which only a relatively small fraction of documents contains highly distinctive vocabulary, making it particularly suitable for evaluating leverage-score and Lewis-weight based sampling strategies.

For both datasets, we compute a rank-$r$ approximation with target rank $r=100$, and the randomized range finder is executed using an oversampling parameter $p=5$ and no power iterations ($q=0$).

When $h=2$, the sampling probabilities are obtained directly from the leverage scores associated with $\mat{U}_r$ and $\widehat{\mat{U}}$, respectively. For $h\neq2$, namely $h=1$ and $h=3$, we instead compute the exact and approximate Lewis weights by applying a fixed-point iteration to~\eqref{lewis_weights_Uk} and~\eqref{lewis_weights_Uk_approx} as mentioned before.
In both cases, each row of $\mat{A}$ is selected independently with a probability $P_i$ proportional to the corresponding leverage score or Lewis weight, scaled according to the target rank $r=100$ and the accuracy parameter $\varepsilon=0.3$. 
Each selected row is subsequently rescaled by the standard factor $P_i^{-1/h}$, yielding the sampled matrix $\mat{R}\in\mathbb{R}^{s\times n}$. Notice that, with this procedure, the number $s$ of selected rows is not prescribed a priori but depends on the sampling probabilities; the values of $s$ obtained in our experiments are reported in Table~\ref{tab:sampled_rows}.

\begin{table}[t]
\centering
\caption{Number $s$ of rows selected by the sampling procedure based on the exact and approximate leverage scores ($h=2$) and Lewis weights ($h=1,3$).}
\label{tab:sampled_rows}
\begin{tabular}{ccccc}
\toprule
 & \multicolumn{2}{c}{Synthetic matrix} & \multicolumn{2}{c}{Reuters matrix} \\
\cmidrule(lr){2-3}\cmidrule(lr){4-5}
$h$ & Exact & RRF & Exact & RRF \\
\midrule
1 & 272 & 964 & 4\,935 & 5\,101 \\
2 & 100 & 110 & 4\,171 & 4\,435 \\
3 & 100 & 101 & 3\,118 & 3\,580 \\
\bottomrule
\end{tabular}
\end{table}

For both matrices and all values of $h$, the approximate probabilities lead to a number of selected rows comparable with the one obtained from the exact quantities. The only noticeable difference occurs for $h=1$ in the case of the synthetic matrix, where the approximate Lewis weights select $964$ rows instead of $272$. 

The quality of the sampled matrix is evaluated by investigating how accurately it preserves the action of $\mat{A}$ on random vectors. Specifically, we generate $1\,000$ independent Gaussian vectors $\vec{x}\sim\mathcal{N}(\vec{0},\mat{I})$, and compute the ratios $\|\mat{R}\vec{x}\|_h/\|\mat{A}\vec{x}\|_h$.
An ideal sampling procedure should produce values close to one, indicating that the sampled matrix preserves the geometry of the range of $\mat{A}$. 

\begin{figure}[t!]
\centering
\pgfplotstableread[header=false]{./data/Lewis_weights_ex1_exact_random.txt}\LWtmp
\pgfplotstabletranspose{\ExactRandom}{\LWtmp}
\pgfplotstableread[header=false]{./data/Lewis_weights_ex1_randomized_random.txt}\LWtmp
\pgfplotstabletranspose{\RandRandom}{\LWtmp}
\pgfplotstableread[header=false]{./data/Lewis_weights_ex1_exact_reuters.txt}\LWtmp
\pgfplotstabletranspose{\ExactReuters}{\LWtmp}
\pgfplotstableread[header=false]{./data/Lewis_weights_ex1_randomized_reuters.txt}\LWtmp
\pgfplotstabletranspose{\RandReuters}{\LWtmp}
\pgfplotstableclear{\LWtmp}
\begin{tikzpicture}
\begin{groupplot}[
  group style={group size=6 by 2, horizontal sep=3pt, vertical sep=8pt,
               y descriptions at=edge left, x descriptions at=edge bottom},
  scale only axis, width=0.138\textwidth, height=0.19\textwidth,
  xmin=-20, xmax=1020, xtick=\empty,
  ymin=0.94, ymax=1.06, ytick={0.95,1,1.05}, ytick pos=left,
  yticklabel style={/pgf/number format/fixed,
                    /pgf/number format/fixed zerofill,
                    /pgf/number format/precision=2},
  tick label style={font=\scriptsize},
  label style={font=\scriptsize},
  title style={font=\scriptsize, yshift=-4pt},
  dots/.style={dot plot, draw=blue!75!black, line width=1.6pt, line cap=round},
  execute at end axis={\draw[red, line width=0.6pt] (axis cs:-20,1) -- (axis cs:1020,1);},
]
\nextgroupplot[title={Exact}, ylabel={Synthetic}]
  \addplot[dots] table[x index=0, y index=1] {\ExactRandom};
\nextgroupplot[title={RRF}]
  \addplot[dots] table[x index=0, y index=1] {\RandRandom};
\nextgroupplot[title={Exact}, xshift=6pt]
  \addplot[dots] table[x index=0, y index=2] {\ExactRandom};
\nextgroupplot[title={RRF}]
  \addplot[dots] table[x index=0, y index=2] {\RandRandom};
\nextgroupplot[title={Exact}, xshift=6pt]
  \addplot[dots] table[x index=0, y index=3] {\ExactRandom};
\nextgroupplot[title={RRF}]
  \addplot[dots] table[x index=0, y index=3] {\RandRandom};
\nextgroupplot[ylabel={Reuters}]
  \addplot[dots] table[x index=0, y index=1] {\ExactReuters};
\nextgroupplot
  \addplot[dots] table[x index=0, y index=1] {\RandReuters};
\nextgroupplot
  \addplot[dots] table[x index=0, y index=2] {\ExactReuters};
\nextgroupplot
  \addplot[dots] table[x index=0, y index=2] {\RandReuters};
\nextgroupplot
  \addplot[dots] table[x index=0, y index=3] {\ExactReuters};
\nextgroupplot
  \addplot[dots] table[x index=0, y index=3] {\RandReuters};
\end{groupplot}
\node[font=\small, anchor=south] at ($(group c1r1.north east)!0.5!(group c2r1.north west)+(0,12pt)$) {$h=1$};
\node[font=\small, anchor=south] at ($(group c3r1.north east)!0.5!(group c4r1.north west)+(0,12pt)$) {$h=2$};
\node[font=\small, anchor=south] at ($(group c5r1.north east)!0.5!(group c6r1.north west)+(0,12pt)$) {$h=3$};
\end{tikzpicture}
\caption{
Preservation of the range geometry through row sampling.
Each subplot reports the ratios $\|\mat{R}\vec{x}\|_h/\|\mat{A}\vec{x}\|_h$ for $1\,000$ independent Gaussian vectors $\vec{x}$ with $h=1$ (left), $h=2$ (center), and $h=3$ (right). For each value of $h$, the left subplot shows the ratios obtained using sampling probabilities computed from the exact dominant left singular subspace, while the right subplot shows the ratios obtained using the randomized approximation generated by RRF. The top row refers to the synthetic random matrix, the bottom row to the Reuters document-term matrix. The red horizontal line indicates the ideal value $1$.
}
\label{fig:explore_range}
\end{figure}
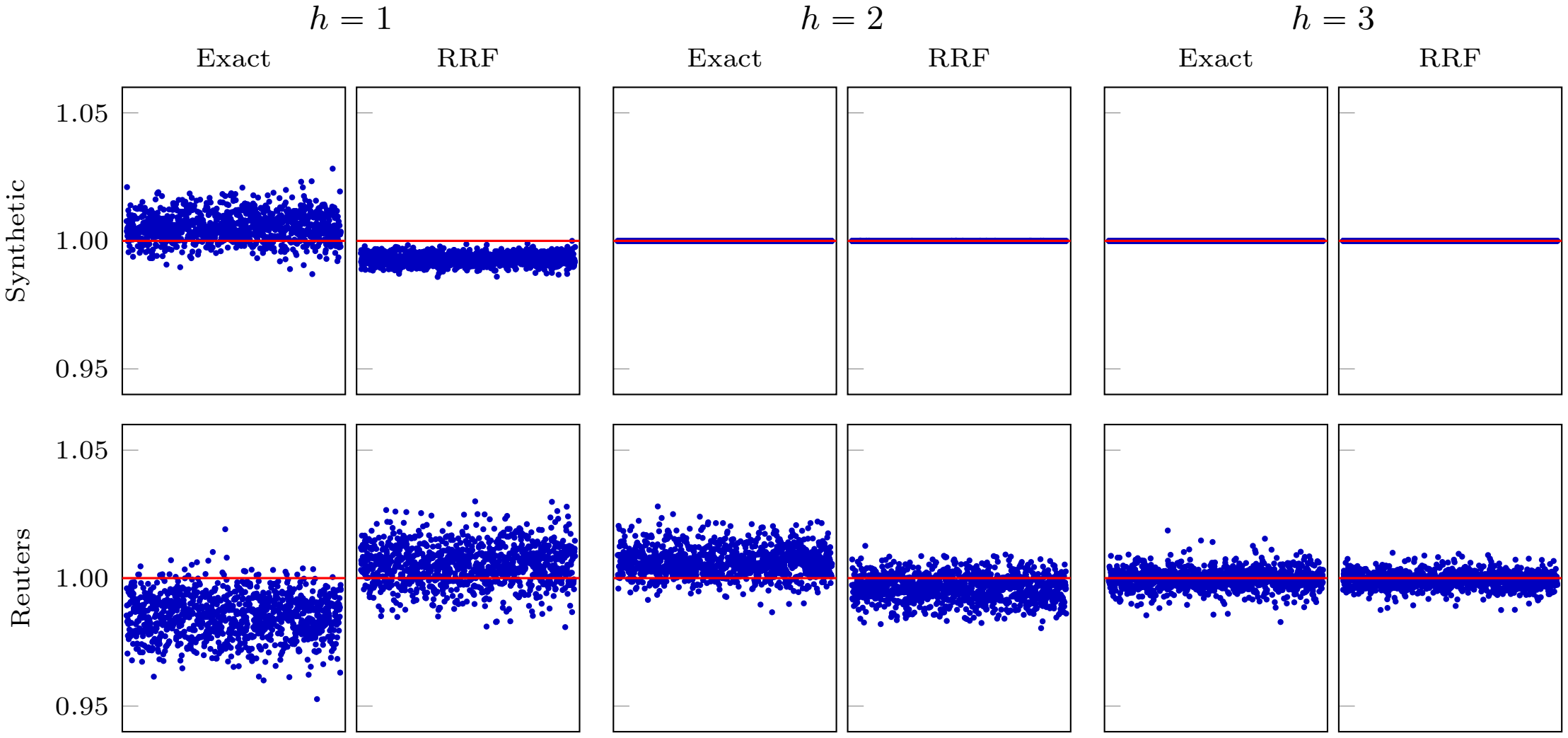

Figure~\ref{fig:explore_range} summarizes the results; for each experiment, the horizontal red line in the figures corresponds to the ideal value $1$. The three columns correspond to the norms $h=1$ (left), $h=2$ (center), and $h=3$ (right). The first row reports the synthetic experiment, whereas the second row presents the results obtained on the Reuters document-term matrix. Within each subplot, the left panel corresponds to sampling based on the exact leverage scores or Lewis weights, while the right panel reports the results obtained using the randomized approximations computed from $\widehat{\mat{U}}$. This comparison shows that 
the approximate sampling distributions obtained by using RRF are able to preserve the same geometric properties as those computed from the exact dominant left singular subspace. 


\paragraph{Visual assessment of leverage score row sampling.}While the previous experiments quantify the ability of the sampled matrices to preserve the action of the original matrix on random vectors, it is also instructive to directly visualize the rows selected by the sampling procedure. To this end, we consider two synthetic sparse matrices of size $2\,000 \times 2\,000$, whose nonzero patterns form easily recognizable geometric shapes: a smiley face and a spiral. These examples provide an intuitive benchmark, as the visual structure of each matrix is determined by a relatively small subset of informative rows. Consequently, an effective sampling strategy should preferentially retain those rows that are most relevant for preserving the underlying geometric pattern.

For both matrices, we compute a rank-$r$ approximation with target rank $r=100$. The randomized approximation is obtained using RRF with oversampling parameter $p=5$ and no power iterations ($q=0$). 
The leverage scores~\eqref{lev_scores_Uk} and~\eqref{lev_scores_Uk_approx} are then employed to construct the row sampling probabilities leading to sampling a similar number of rows in both cases.

Rather than evaluating approximation errors, the objective of this experiment is purely qualitative. The sampled matrices are visualized through their sparsity patterns and compared with the original matrices. If the randomized approximation accurately captures the dominant column space, then the leverage scores computed from $\widehat{\mat{U}}$ should identify essentially the same informative rows as those obtained from the exact singular vectors. Consequently, the sampled matrices should preserve the principal geometric features of the original patterns.

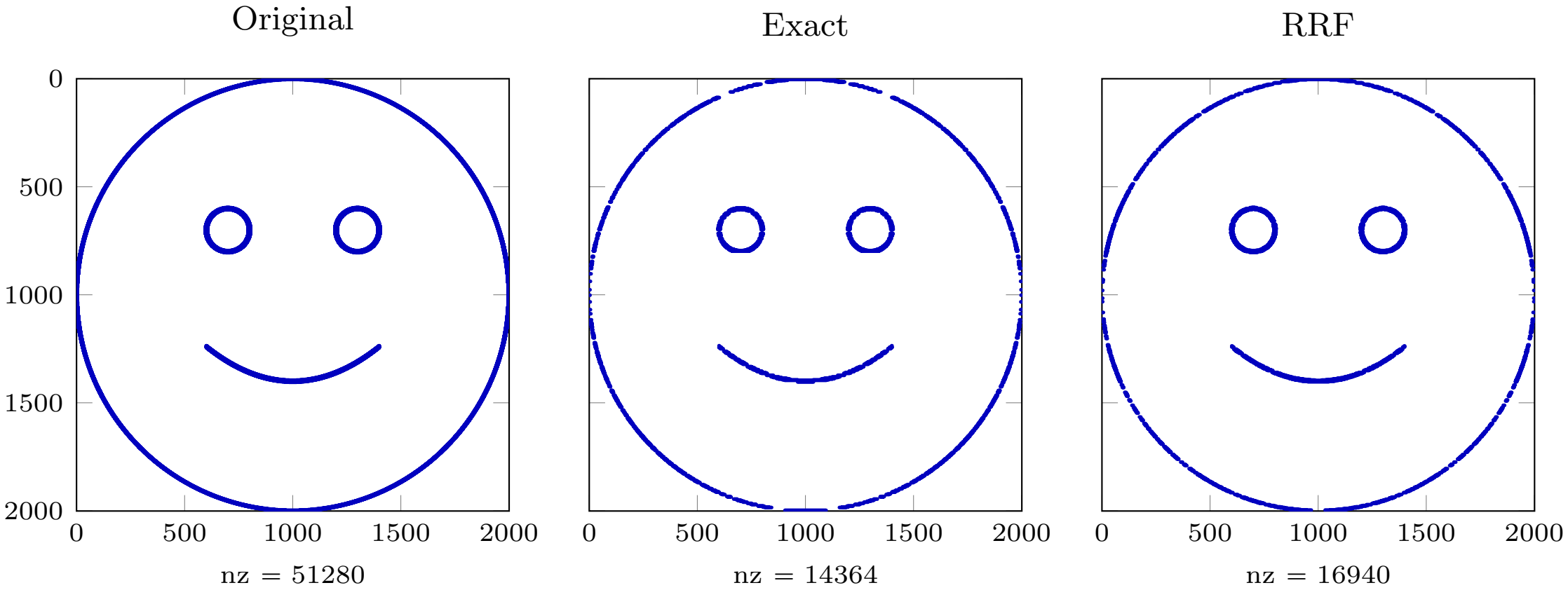
\begin{figure}[t!]
\centering
\begin{tikzpicture}
\begin{groupplot}[spy plot, group style={group size=3 by 1,
                   horizontal sep=0.05\textwidth, y descriptions at=edge left}]
  \nextgroupplot[title={Original},   xlabel={nz $=51280$}]
  \nextgroupplot[title={Exact},      xlabel={nz $=14364$}]
  \nextgroupplot[title={RRF}, xlabel={nz $=16940$}]
\end{groupplot}
\spyruns{group c1r1}{./data/spy_smile_A.dat}
\spyruns{group c2r1}{./data/spy_smile_exact.dat}
\spyruns{group c3r1}{./data/spy_smile_randomized.dat}
\end{tikzpicture}
\caption{Row sampling of the smiley matrix using leverage scores. From left to right: the original sparse matrix, the sampled matrix obtained using the exact leverage scores computed from the dominant left singular subspace, and the sampled matrix obtained using the leverage scores computed from the randomized approximation generated by the randomized range finder with target rank $r=100$, oversampling parameter $p=5$, and no power iterations ($q=0$).}
\label{fig:spy_smile}
\end{figure}

\begin{figure}[t!]
\centering
\begin{tikzpicture}
\begin{groupplot}[spy plot, group style={group size=3 by 1,
                   horizontal sep=0.05\textwidth, y descriptions at=edge left}]
  \nextgroupplot[title={Original},   xlabel={nz $=28339$}]
  \nextgroupplot[title={Exact},      xlabel={nz $=10552$}]
  \nextgroupplot[title={RRF}, xlabel={nz $=9405$}]
\end{groupplot}
\spyruns{group c1r1}{data/spy_spiral_A.dat}
\spyruns{group c2r1}{data/spy_spiral_exact.dat}
\spyruns{group c3r1}{data/spy_spiral_randomized.dat}
\end{tikzpicture}
\caption{Row sampling of the spiral matrix using leverage scores. From left to right: the original sparse matrix, the sampled matrix obtained using the exact leverage scores computed from the dominant left singular subspace, and the sampled matrix obtained using the leverage scores computed from the randomized approximation generated by the randomized range finder with target rank $r=100$, oversampling parameter $p=5$, and no power iterations ($q=0$).}
\label{fig:spy_spiral}
\end{figure}
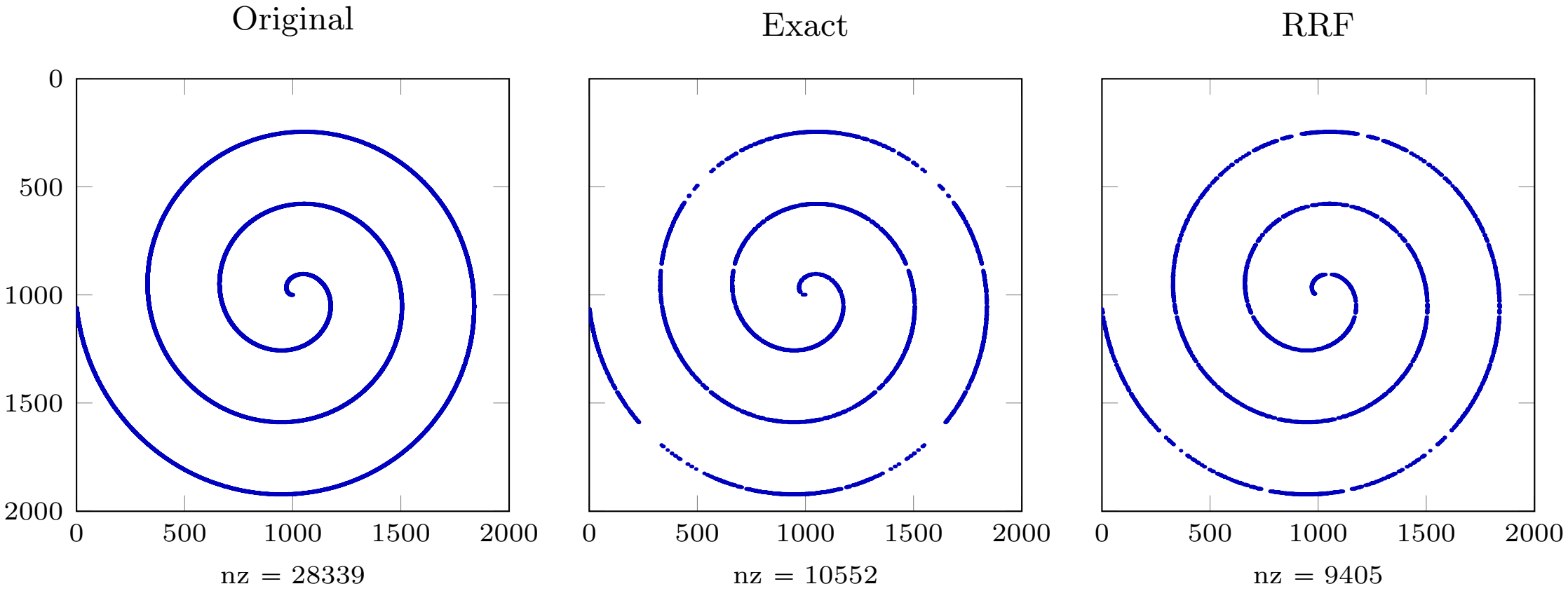

Figures~\ref{fig:spy_smile} and~\ref{fig:spy_spiral} report the results for the smiley face and spiral matrices, respectively. In each figure, the left panel displays the original sparse matrix, the central panel shows the rows selected using the exact leverage scores, and the right panel reports the rows selected using the leverage scores computed from the randomized approximation. For the smiley matrix, the exact and randomized approaches select $464$ and $455$ rows, respectively, while for the spiral matrix the corresponding numbers are $463$ and $444$. These visual comparisons provide an immediate assessment of the ability of the proposed randomized strategy to reproduce the sampling behavior of the exact leverage-score method while avoiding the computation of a full singular value decomposition.



\section{Conclusions}

In this work, we studied the approximation of statistical leverage scores, matrix coherence, and Lewis weights using randomized approximations of dominant singular subspaces. Our goal was to reduce the cost of computing these quantities while maintaining accurate approximations.

For leverage scores and coherence, we derived deterministic error bounds in terms of the largest principal angle between the exact and approximate singular subspaces. Combined with convergence results for randomized subspace iteration, these bounds show how the approximation error depends on the singular value gap and the number of power iterations. Our results can be recast in terms of probabilistic bounds when, e.g., the sketching matrix $\mat{\Omega}$ is Gaussian. 

We also studied Lewis weights, whose nonlinear definition makes their analysis more challenging. We showed that, under suitable assumptions, the logarithmic distance between exact and approximate Lewis weights can be bounded in terms of the subspace approximation error and a conditioning factor related to the scaling matrix.

The reported numerical experiments support our theoretical findings and show that randomized subspace approximations can provide accurate estimates of leverage scores, coherence, and Lewis weights at a lower computational cost than a deterministic truncated SVD.

Several directions remain open for future work. In particular, sharper bounds for the Lewis weights, especially bounds with a weaker dependence on the conditioning factor, would be desirable. It would also be interesting to study the proposed approach for other randomized subspace methods and for problems with small singular value gaps. Finally, applying these approximations to large-scale and distributed randomized algorithms could further demonstrate their practical benefits.

\section*{Acknowledgments} Both authors are members of the Indam-GNCS research group. The authors thank Arvind K. Saibaba for fruitful discussions on a early version of this work and pointing us to~\cite{HIW2015} and~\cite{Townsend2026}. 
The authors acknowledge that they conducted some of this work at the Institute for
Computational and Experimental Research in Mathematics (ICERM) in Providence,
USA, which is supported by the National Science Foundation under Grant No. DMS-
1929284, while participating in the Stochastic and Randomized Algorithms program,
Spring semester 2026.


\bibliographystyle{plain}
\bibliography{bib1}

@article{KT_survey,
author = {Kireeva, A. and Tropp, J. A.},
title = {{Randomized Matrix Computations: Themes and Variations}},
note = {ArXiv Preprint: 2402.17873},
year = {2024},
}

@article{EKN_survey,
author = {Epperly, E. N. W. and Kressner, D. and Nakatsukasa, Y.},
title = {{Randomized Algorithms in Numerical Linear Algebra for Scientific Computing}},
note = {ArXiv Preprint: 2610.38157},
year = {2026},
}

@article{Halko2010,
author = {Halko, N. and Martinsson, P. G. and Tropp, J. A.},
title = {{Finding Structure with Randomness: Probabilistic Algorithms for Constructing Approximate Matrix Decompositions}},
journal = {SIAM Review},
volume = {53},
number = {2},
pages = {217-288},
year = {2011},
doi = {10.1137/090771806},
}

@article{Saibaba2019,
author = {Saibaba, A. K.},
title = {{Randomized Subspace Iteration: Analysis of Canonical Angles and Unitarily Invariant Norms}},
journal = {SIAM Journal on Matrix Analysis and Applications},
volume = {40},
number = {1},
pages = {23-48},
year = {2019},
doi = {10.1137/18M1179432},
}

@article{Martinsson_Tropp_2020, 
title={{Randomized Numerical Linear Algebra: Foundations and Algorithms}}, 
volume={29}, 
DOI={10.1017/S0962492920000021}, 
journal={Acta Numerica}, 
author={Martinsson, P.-G. and Tropp, J. A.}, 
year={2020}, 
pages={403–572}}

@article{Mahoney2011,
author = {Mahoney, M. W.},
title = {{Randomized Algorithms for Matrices and Data}},
year = {2011},
issue_date = {February 2011},
publisher = {Now Publishers Inc.},
address = {Hanover, MA, USA},
volume = {3},
number = {2},
doi = {10.1561/2200000035},
journal = {Found. Trends Mach. Learn.},
pages = {123–224},
}

@article{Drineas2012,
author = {Drineas, P. and Magdon-Ismail, M. and Mahoney, M. W. and Woodruff, D. P.},
title = {{Fast Approximation of Matrix Coherence and Statistical Leverage}},
year = {2012},
volume = {13},
number = {1},
journal = {J. Mach. Learn. Res.},
pages = {3475–3506},
}

@inproceedings{Cohen2015,
author = {Cohen, M. B. and Peng, R.},
title = {{${\ell}^p$ Row Sampling by Lewis Weights}},
year = {2015},
isbn = {9781450335362},
publisher = {Association for Computing Machinery},
doi = {10.1145/2746539.2746567},
booktitle = {Proceedings of the Forty-Seventh Annual ACM Symposium on Theory of Computing},
pages = {183–192},
}

@article{Clarkson2017,
author = {Clarkson, K. L. and Woodruff, D. P.},
title = {{Low-Rank Approximation and Regression in Input Sparsity Time}},
year = {2017},
publisher = {Association for Computing Machinery},
volume = {63},
number = {6},
doi = {10.1145/3019134},
journal = {J. ACM},
articleno = {54},
}

@book{StewartSun1990,
  address = {Boston},
  author = {Stewart, G. W. and Sun, J.-G.},
  publisher = {Academic},
  refid = {864877974},
  series = {Computer Science and Scientific Computing},
  title = {{Matrix Perturbation Theory}},
  year = 1990
}

@article{Lewis1978,
author = {Lewis, D.},
journal = {Studia Mathematica},
language = {eng},
number = {2},
pages = {207-212},
title = {{Finite Dimensional Subspaces of $L_p$}},
url = {http://eudml.org/doc/218208},
volume = {63},
year = {1978},
}

@article{Dong2024,
author = {Dong, Y. and Martinsson, P.-G. and Nakatsukasa, Y.},
title = {{Efficient Bounds and Estimates for Canonical Angles in Randomized Subspace Approximations}},
journal = {SIAM Journal on Matrix Analysis and Applications},
volume = {45},
number = {4},
pages = {1978-2006},
year = {2024},
doi = {10.1137/23M1584733},
}

@article{Drineas2008,
author = {Drineas, P. and Mahoney, M. W. and Muthukrishnan, S.},
title = {Relative-Error {CUR} Matrix Decompositions},
journal = {SIAM Journal on Matrix Analysis and Applications},
volume = {30},
number = {2},
pages = {844-881},
year = {2008},
doi = {10.1137/07070471X},
}

@misc{Townsend2026,
      title={{Beyond Singular Value Gaps in Randomized Subspace Approximation}}, 
      author={Wang, C. and Townsend, A.},
      year={2026},
      note= {ArXiv Preprint: 2603.01191},
}

@article{Sobczyk2021,
author = {Sobczyk, A. and Gallopoulos, E.},
title = {{Estimating Leverage Scores via Rank Revealing Methods and Randomization}},
journal = {SIAM Journal on Matrix Analysis and Applications},
volume = {42},
number = {3},
pages = {1199-1228},
year = {2021},
doi = {10.1137/20M1314471},
}

@article{Gu2015,
author = {Gu, M.},
title = {{Subspace Iteration Randomization and Singular Value Problems}},
journal = {SIAM Journal on Scientific Computing},
volume = {37},
number = {3},
pages = {A1139-A1173},
year = {2015},
doi = {10.1137/130938700},
}

@article{Dasgupta2009,
author = {Dasgupta, A. and Drineas, P. and Harb, B. and Kumar, R. and Mahoney, M. W.},
title = {{Sampling Algorithms and Coresets for $\ell_p$ Regression}},
journal = {SIAM Journal on Computing},
volume = {38},
number = {5},
pages = {2060-2078},
year = {2009},
doi = {10.1137/070696507},
}

@article{HIW2015,
author = {Holodnak, J. T. and Ipsen, I. C. F. and Wentworth, T.},
title = {{Conditioning of Leverage Scores and Computation by QR Decomposition}},
journal = {SIAM Journal on Matrix Analysis and Applications},
volume = {36},
number = {3},
pages = {1143-1163},
year = {2015},
doi = {10.1137/140988541},
}

@article{ZhangetAL2018,
author = {Zhang, J. and Saibaba, A. K. and Kilmer, M. E. and Aeron, S.},
title = {{A Randomized Tensor Singular Value Decomposition Based on the t-product}},
journal = {Numerical Linear Algebra with Applications},
volume = {25},
number = {5},
pages = {e2179},
doi = {10.1002/nla.2179},
year = {2018}
}

@article{BjoG73,
  author  = { Bj\"orck,~\AA. and Golub, G. H.},
  title   = {Numerical Methods for Computing Angles Between Linear Subspaces},
  journal = {Mathematics of Computation},
  volume  = {27},
  number  = {123},
  year    = {1973},
  pages   = {579--594},
  doi     = {10.1090/S0025-5718-1973-0348991-3}
}

@article{ZhuKnyazev2013,
url = {https://doi.org/10.1515/jnum-2013-0013},
title = {Angles between subspaces and their tangents},
title = {},
author = {P. Zhu and A.V. Knyazev},
pages = {325--340},
volume = {21},
number = {4},
journal = {Journal of Numerical Mathematics},
doi = {doi:10.1515/jnum-2013-0013},
year = {2013},
lastchecked = {2026-11-15}
}

@book{Golub_Van_Loan_book,
  author    = {Golub, Gene H. and Van Loan, Charles F.},
  title     = {Matrix Computations},
  edition   = {Fourth},
  publisher = {Johns Hopkins University Press},
  address   = {Baltimore, MD},
  year      = {2013},
  isbn      = {978-1-4214-0794-4}
}

\end{document}